\documentclass[11pt,letterpaper,reqno]{amsart}

\usepackage[T1]{fontenc}
\usepackage{amssymb,aliascnt}
\usepackage[margin=1.08in]{geometry}
\usepackage[colorlinks=true,linkcolor=blue,citecolor=blue,urlcolor=blue]{hyperref}
\usepackage[protrusion=true,expansion=false]{microtype}
\usepackage[nosort,nocompress,space]{cite}
\usepackage{graphicx,tikz,placeins,booktabs,tabularx}
\usetikzlibrary{arrows.meta,calc}

\allowdisplaybreaks
\numberwithin{equation}{section}
\newtheorem{theorem}{Theorem}[section]
\newaliascnt{proposition}{theorem}
\newtheorem{proposition}[proposition]{Proposition}
\aliascntresetthe{proposition}
\newaliascnt{lemma}{theorem}
\newtheorem{lemma}[lemma]{Lemma}
\aliascntresetthe{lemma}

\newcommand{\R}{\mathbb R}
\newcommand{\dd}{\,\mathrm d}
\newcommand{\supp}{\operatorname{supp}}
\newcommand{\BS}{\operatorname{BS}}
\newcommand{\sym}{\operatorname{sym}}

\title[Strong ill-posedness in $L^p$ for the Navier--Stokes equations]
{Vortex ring expansion mechanism for strong ill-posedness of the Navier--Stokes equations}

\author{Qionglei Chen}
\address{Qionglei Chen
	\newline \indent
	Institute of Applied Physics and Computational Mathematics, 100088 Beijing, China}
\email{chen\_qionglei@iapcm.ac.cn}

\author{Yaowei Xie}
\address{Yaowei Xie
	\newline \indent
	Institute of Applied Physics and Computational Mathematics, 100088 Beijing, China}
\email{mathxyw@163.com}

\begin{document}

\begin{abstract}
	We prove strong ill-posedness for the three-dimensional Navier--Stokes equations in $L^p(\mathbb R^3)$ for $2<p<3$, via norm inflation of the velocity. 
The range is sharp at both endpoints, since norm inflation is ruled out in $L^2(\R^3)$ by the energy inequality and in $L^3(\R^3)$ by Kato's global control for sufficiently small initial data \cite{Kato84}.
The construction exploits the radial expansion of a thin vortex ring driven by a smooth approximation of Hill's spherical vortex, with a fixed fraction of its circulation remaining concentrated on a small scale after expansion.
\end{abstract}

\maketitle


\section{Introduction}\label{intro}

\subsection{Background}
We consider the incompressible Navier--Stokes equations on $(0,T)\times\R^3$ for a given $T>0$:
\begin{equation}\label{1.1}
	\begin{cases}
		\partial_tu-\Delta u+(u\cdot\nabla)u+\nabla P=0,\\
		\nabla\cdot u=0,\\
		u(0,x)=u_0(x).
	\end{cases}
\end{equation}
Here $u=u(t,x)\in\R^3$ and $P=P(t,x)$ denote the velocity and pressure.

The equations \eqref{1.1} are invariant under the scaling
\[
u_\lambda(t,x)=\lambda u(\lambda^2t,\lambda x),
\quad
P_\lambda(t,x)=\lambda^2 P(\lambda^2t,\lambda x),
\]
and the velocity satisfies
\[
\|u_\lambda(t,\cdot)\|_{L^p}
=\lambda^{1-3/p}\|u(\lambda^2 t,\cdot)\|_{L^p}.
\]
Under this scaling, the Lebesgue space $L^p$ is supercritical for $p<3$,
critical for $p=3$, and subcritical for $p>3$.
More generally, the homogeneous Sobolev spaces
$\dot W^{s,q}$ and the homogeneous Besov spaces
$\dot B^s_{q,r}$ are critical when $s=3/q-1$.

We now review some known results on well-posedness and ill-posedness according to this classification.

\medskip
\noindent\textbf{Well-posedness.}

In the critical Lebesgue space $L^3(\R^3)$, Kato~\cite{Kato84} established local well-posedness for arbitrary initial data, with the existence time depending on the profile of the data rather than solely on their $L^3$ norm, and global well-posedness for sufficiently small data.
For similar results in critical Sobolev and Besov spaces, see \cite{FK64,CMP94,BCD11}.
Global well-posedness for sufficiently small initial data in $\mathrm{BMO}^{-1}(\R^3)$ was established in \cite{KT01}. 
For subcritical spaces $L^p(\R^3)$ with $3<p<\infty$, local well-posedness holds for arbitrary initial data \cite{FJR72,Giga86}, while global regularity for general data remains open.

For the supercritical Lebesgue spaces $L^p(\R^3)$
with $p<3$. Leray \cite{Ler34} proved global existence of weak solutions for initial data in $L^2(\R^3)$, these weak solutions are called Leray--Hopf solutions. Calder\'on \cite{Cal90} extended global existence to $L^p(\R^3)$ for $2<p<3$. Global regularity of Leray--Hopf solutions to the three-dimensional Navier--Stokes equations remains open.
As a partial answer, Escauriaza, Seregin, and \v{S}ver\'ak~\cite{ESS03} proved that a Leray--Hopf
solution remains regular up to any finite time $T>0$, provided its $L^3$ norm is uniformly bounded on $(0,T)$, namely, $u\in L^\infty(0,T;L^3(\R^3))$.

\medskip
\noindent\textbf{Ill-posedness.}

For the forced Navier--Stokes equations on $\R^3$, OpenAI~\cite{OpenAI26} constructs a solution with $u_0=0$ and a smooth force compactly supported in space and time, such that $\|u(t)\|_{L^\infty}$ blows up in finite time while the kinetic energy remains bounded.
For the unforced equations \eqref{1.1}, Alp\"oge and Buckmaster~\cite{AB26} announce finite-time blowup of $\|\nabla u(t)\|_{L^2}$ for smooth compactly supported initial data.
Their proof relies on a backward discretely self-similar solution, whose existence requires a computer-assisted verification.

It was conjectured in \cite{Mey97,Can04} that the Navier--Stokes equations are ill-posed in the largest critical Besov space $\dot B^{-1}_{\infty,\infty}(\R^3)$.
Bourgain and Pavlovi\'c \cite{BP08} confirmed this conjecture by proving norm inflation, which is a form of strong ill-posedness.
Yoneda \cite{Yon10} and Wang \cite{Wan15} further established norm inflation in $\dot B^{-1}_{\infty,r}(\R^3)$ for $r>2$ and $1\le r\le2$, respectively.
For further results on ill-posedness in $\R^3$, see \cite{Ger08,CS10}, and for related results on $\mathbb T^3$, see \cite{CD14,Pal25}.

In supercritical spaces, Luo \cite{Luo24} established norm inflation in $H^s(\R^3)$ for $0<s<1/2$, and later extended this result to $\dot B^s_{q,r}(\R^3)$ for $1\le q,r\le\infty$, $-3<s-3/q<-1$ with $s\ne0$ \cite{Luo}. 
These constructions rely on oscillatory mechanisms:
mixing drives a forward energy cascade for $s>0$,
while unmixing drives a backward energy cascade for $s<0$.

In \cite{Luo24}, Luo further observed that growth in $L^p$ requires substantial spatial concentration, 
{\bf which is difficult to realize in incompressible flows.} Luo~\cite{Luo} subsequently raised the following open question: {\bf whether norm inflation occurs in $L^p(\mathbb R^3)$ with $2<p<3$ for the three-dimensional incompressible Navier--Stokes equations.}

We answer this question affirmatively in Theorem~\ref{thm1.1}. Table~\ref{tab1} compares our result with
those of Luo~\cite{Luo24,Luo}.

\begin{table}[!htbp]
	\caption{Norm inflation for the three-dimensional
		Navier--Stokes equations in supercritical spaces.}
	\label{tab1}
	\centering
	\small
	\setlength{\tabcolsep}{6pt}
	\renewcommand{\arraystretch}{1.2}
\begin{tabularx}{\textwidth}{@{}l
	>{\raggedright\arraybackslash}X
	>{\raggedright\arraybackslash}p{.38\textwidth}@{}}
		\toprule
		Reference & Space and range & Main mechanism \\
		\midrule
		\cite{Luo24}
		& $H^s$, $0<s<1/2$
		& Swirl oscillations generated by a rotating vortex ring \\
		\addlinespace
		\cite{Luo}
		& $\dot B^s_{q,r}$, $s\ne0$,
		$-3<s-3/q<-1$, $1\le q,r\le\infty$
		& Forward energy cascade ($s>0$) and backward energy cascade ($s<0$)\\
		\addlinespace
		This paper
		& $L^p$, $2<p<3$
		& Vortex ring expansion driven by Hill's spherical vortex\\
		\bottomrule
\end{tabularx}
\end{table}

\subsection{Main result}

A self-similar solution $u$ as in \cite{AB26} blows up at the origin as $t\to T$ and satisfies
$|u(t,x)|\lesssim (|x|+\sqrt{T-t})^{-1}$.
Hence, for $2<p<3$,
\[
\sup_{0<t<T}\|u(t)\|_{L^p(B_r(0))}
\lesssim_p r^{3/p-1}\to0
\qquad\text{as }r\to 0.
\]
Thus, even as the velocity $u$ blows up, its $L^p$ norm near the singularity can be made uniformly small.
In contrast, Theorem~\ref{thm1.1} establishes arbitrarily large growth of the $L^p(\R^3)$ norm in arbitrarily short time while the solution remains smooth.

\begin{theorem}\label{thm1.1}
Let $2<p<3$. For every $\varepsilon>0$,
	there exist $u_0\in C_c^\infty(\R^3;\R^3)$,
	a time $0<t_\varepsilon<\varepsilon$, and a solution
	$u\in C^\infty([0,t_\varepsilon]\times\R^3)
\cap C([0,t_\varepsilon];H^3(\R^3))$
	of \eqref{1.1} with $u(0)=u_0$, such that
	\begin{equation}\label{1.2}
		\|u_0\|_{L^p}<\varepsilon,
		\qquad
		\|u(t_\varepsilon)\|_{L^p}>\varepsilon^{-1}.
	\end{equation}
\end{theorem}

\begin{figure}[!htb]
	\centering
	\begingroup
	\definecolor{pRangeOrange}{HTML}{DF793A}
	\definecolor{pRangeInk}{HTML}{354956}
	\begin{tikzpicture}[
		x=1cm,y=1cm,
		font=\sffamily\fontsize{10}{12}\selectfont,
		text=pRangeInk,
		>={Stealth[length=1.6mm,width=1.15mm]},
		pregime/.style={draw=pRangeInk!50,line width=.5pt},
		note/.style={align=center,anchor=north,inner sep=0pt}
		]
		\path[use as bounding box] (0,-2.05) rectangle (15.2,1.18);

		\draw[pregime] (1.2,.68) -- (7.92,.68);
		\draw[pregime] (1.2,.58) -- (1.2,.78);
		\draw[pregime] (7.92,.58) -- (7.92,.78);
		\node at (4.56,1.02) {Supercritical};
		
		\node at (8.6,1.02) {Critical};
		\draw[pregime] (8.6,.72) -- (8.6,.24);
		
		\draw[pregime] (9.28,.68) -- (14.45,.68);
		\draw[pregime] (9.28,.58) -- (9.28,.78);
		\draw[pregime,->] (14.15,.68) -- (14.45,.68);
		\node at (11.86,1.02) {Subcritical};
		
		\draw[draw=pRangeInk!75,line width=.75pt,->]
		(1.2,0) -- (14.78,0);
		\node[anchor=west,inner sep=1pt] at (14.84,0) {$p$};
		
		\draw[draw=pRangeOrange,line width=4pt,line cap=butt]
		(1.2,0) -- (8.6,0);
		\foreach \endpoint in {1.2,8.6}
		\draw[draw=pRangeOrange,fill=white,line width=1pt]
		(\endpoint,0) circle[radius=.105];
		
		\node[anchor=north] at (1.2,-.18) {$2$};
		\node[anchor=north] at (8.6,-.18) {$3$};
		
		\draw[pregime] (1.2,-.55) -- (1.2,-.73);
		\node[note,text width=2.35cm] at (1.2,-.85)
		{Energy inequality \cite{Ler34}};
		
		\draw[draw=pRangeOrange!70,line width=.5pt]
		(4.8,-.12) -- (4.8,-.73);
		\node[note,text width=4.7cm,
		text=pRangeOrange!75!black] at (4.8,-.85)
		{Norm inflation\\
			Theorem~\ref{thm1.1} (this paper)};

		\draw[pregime] (8.6,-.55) -- (8.6,-.73);
		\node[note,text width=3.4cm] at (8.6,-.85)
		{Global control\\
			for small data \cite{Kato84}};
		
		\node[note,text width=4.15cm,
		font=\sffamily\fontsize{9}{11}\selectfont]
		at (12.55,-.85)
		{Short-time $L^p$ control\\
			$3<p<\infty$: \cite{FJR72,Giga86}\\
			$p=\infty$: \cite{GIM99}};
		
	\end{tikzpicture}
	\endgroup
	
	\caption{The sharp range of strong ill-posedness in $L^p(\R^3)$ for $2\le p\le\infty$.}
	\label{fig1}
\end{figure}
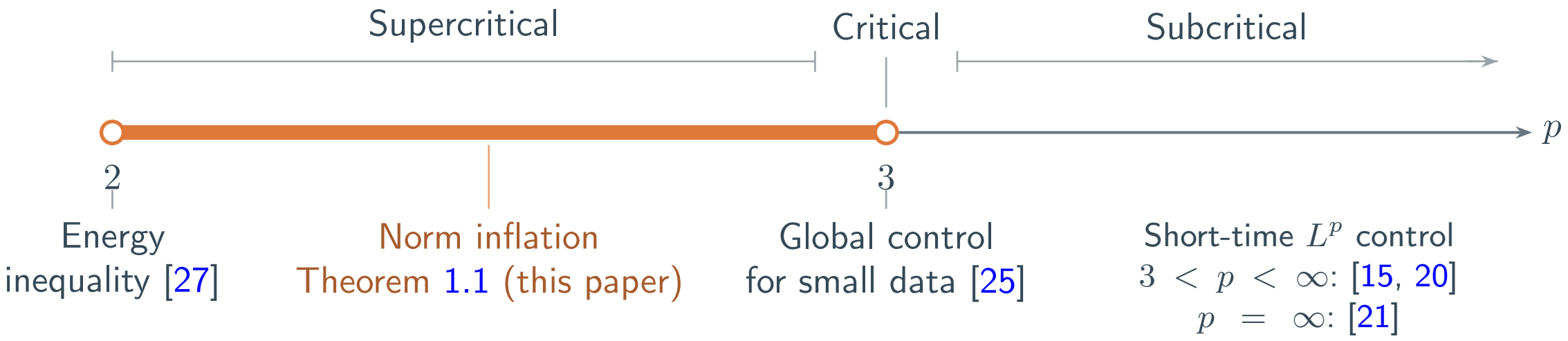

The constructed solution $u$ is both a mild solution and a Leray--Hopf solution on $[0,t_\varepsilon]$.
For these solution classes, the range $2<p<3$ in Theorem~\ref{thm1.1} is sharp among the Lebesgue spaces $L^p(\R^3)$ with $2\le p\le\infty$.
Indeed, at $p=2$, the energy inequality for Leray--Hopf
solutions of \eqref{1.1} gives
\[
\|u(t)\|_{L^2}^2
+2\int_0^t\|\nabla u(s)\|_{L^2}^2\dd s
\le\|u_0\|_{L^2}^2,
\]
and hence $\|u(t)\|_{L^2}\le\|u_0\|_{L^2}$.
At $p=3$, Kato \cite{Kato84} proved the existence of
a unique global mild solution for sufficiently small initial data,
with
\[
\sup_{t\ge0}\|u(t)\|_{L^3}
\le C\|u_0\|_{L^3}.
\]
For $3<p\le\infty$, the local $L^p$ theory \cite{FJR72,Giga86,GIM99} gives
\[
\sup_{0\le t\le T}\|u(t)\|_{L^p}
\le2\|u_0\|_{L^p}
\]
provided that $T^{(1-3/p)/2}\|u_0\|_{L^p}\le c_p$.
Norm inflation is therefore ruled out for $p=2$ and $3\le p\le\infty$.
Figure~\ref{fig1} summarizes the results for $2\le p\le\infty$.

\subsection{Ideas of the proof}

We outline the main ideas of the proof in three steps.
The key mechanism is the radial expansion of a vortex ring while maintaining its circulation concentrated on a small scale, leading to arbitrarily large growth of the $L^p$ norm of the velocity for the Euler equations.
We then show that this growth persists for the Navier--Stokes equations on a time scale before viscous effects become significant.

\subsubsection{Step 1. Radial expansion of the vortex ring.}
\leavevmode\par
\noindent\emph{Step 1.1. Motivation.}
Consider a thin vortex ring of initial radius $R(0)$ whose cross section at $t=0$ is a disk of radius $b(0)\ll R(0)$.
Let $w(t,r,z)\ge0$ denote its angular vorticity. The circulation
\[
\Gamma:=\int_{(0,\infty)\times\R}w(t,r,z)\dd r\dd z>0
\]
is conserved in time.
Suppose that the ring evolves with radius $R(t)$ and retains a circular cross section of radius $b(t)$.
Stokes' theorem then gives
\begin{equation}\label{1.3}
	\|u(t)\|_{L^p(\R^3)}
	\gtrsim \Gamma R(t)^{1/p}b(t)^{2/p-1}.
\end{equation}
By incompressibility, the volume of the vortex ring is conserved, so that
\(R(t)b(t)^2=R(0)b(0)^2\).
Substituting this relation into \eqref{1.3} yields
\[
\|u(t)\|_{L^p(\R^3)}
\gtrsim \Gamma R(t)^{1/2}
\bigl(R(0)b(0)^2\bigr)^{1/p-1/2}.
\]
The factor $R(t)^{1/2}$ shows that radial expansion of the vortex ring leads to an increase in the $L^p$ norm of $u(t)$.

\begin{figure}[!htb]
	\centering
	\input{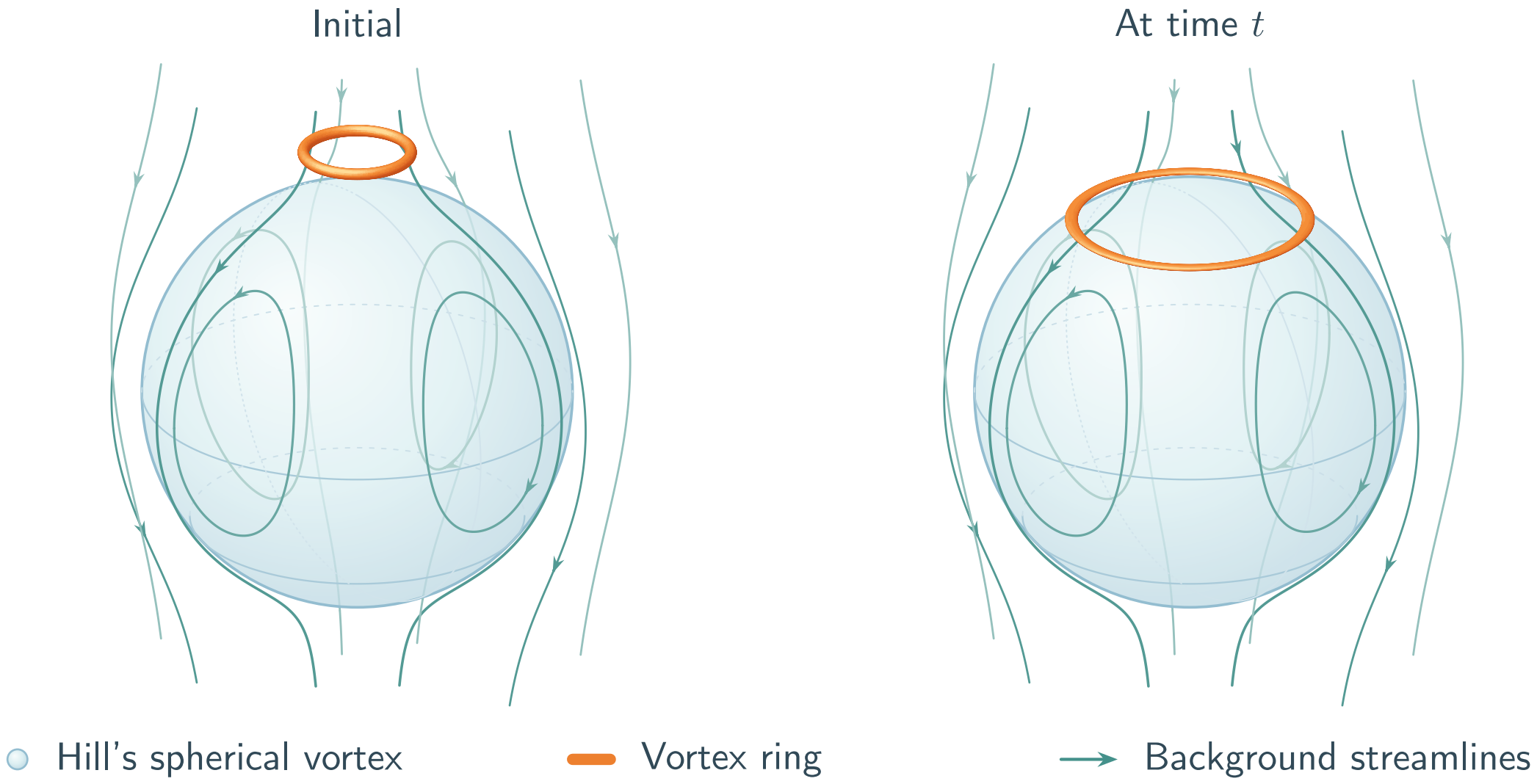}
\caption[Schematic of a thin vortex ring moving away from the symmetry axis near the front of Hill's vortex. The streamlines are those of Hill's vortex in its translating frame.]{Radial expansion of a thin vortex ring driven by the exterior flow of Hill's spherical vortex in the translating frame.}
	\label{fig2}
\end{figure}

\noindent\emph{Step 1.2. Construction of the background flow.}
Radial expansion is not automatic for an isolated vortex ring.
Our key finding is that the exterior flow near the front pole of Hill's spherical vortex \cite{Hill94} moves away from the symmetry axis.
A smooth approximation of Hill's vortex is therefore used as the background flow, and a thin vortex ring is placed with its cross section centered on an exterior streamline near the front pole; see Figure~\ref{fig2}.

Both vortices involved in our construction have been extensively studied.
For the structure, stability and axial propagation of vortex rings, see \cite{FB74,Cao26,BCM22,GJZ}.
The orbital stability of Hill's spherical vortex and filamentation near it have been studied in \cite{Choi24,CJ}.

We now describe the construction in more detail.
Hill's spherical vortex is an explicit traveling wave of the Euler equations.
Write $x=(x_1,x_2,x_3)\in\R^3$, $r=(x_1^2+x_2^2)^{1/2}$, $z=x_3$, and set $\mathbf e_\theta=r^{-1}(-x_2,x_1,0)$ for $r>0$.
Its angular vorticity and velocity are given by
\[
w_H(t,r,z)=\frac{15}{2}r\mathbf1_{\{r^2+(z-t)^2<1\}},
\qquad
U_H(t)=\BS[w_H(t)\mathbf e_\theta].
\]
In the translating frame, let $\zeta=z-t$ and define the steady velocity field
$
V(r,\zeta)=(U_H^r,U_H^z)(t,r,\zeta+t)-(0,1).
$
In the exterior region $r^2+\zeta^2>1$, the explicit velocity formula in \cite{CJ} yields
\[
\frac{V^r(r,\zeta)}{r}
=\frac{3\zeta}{2(r^2+\zeta^2)^{5/2}}
\longrightarrow\frac32
\quad\text{as }(r,\zeta)\to(0,1).
\]
Thus, the flow moves away from the symmetry axis along exterior streamlines near the front pole.

For each sufficiently large $M$, we choose an exterior streamline of Hill's vortex and a time $T_M>0$ such that the distance from the symmetry axis increases by a factor of $M$ along this streamline over $[0,T_M]$.
We then construct a smooth background flow by approximating Hill's vortex, with angular vorticity $w_M$ and velocity $U_M=\BS[w_M\mathbf e_\theta]$.
The approximation is chosen so that the corresponding trajectory $X_M=(R_M,Z_M)$ satisfies
\[
\frac12 M R_M(0)\le R_M(T_M)\le2M R_M(0)
\]
and remains separated from both the symmetry axis and the support of $w_M(t)$ throughout $[0,T_M]$.

\noindent\emph{Step 1.3. The vortex ring and its evolution.}
We place a thin vortex ring with its cross section centered at $X_M(0)=(R_M(0),Z_M(0))$.
Let $f\in C_c^\infty(D_1(0))$ be nonnegative with $\int_{\R^2}f=1$, and set
\[
w_{s,a}(0,r,z)=\Gamma a^{-2}
f\left(\frac{(r,z)-X_M(0)}a\right),
\quad
\Gamma=a^\gamma
\]
with $0<\gamma<1-\frac2p$.

Let $w_a$ solve the angular vorticity equation for the three-dimensional axisymmetric Euler equations without swirl,
\[
\partial_t w_a+U_a\cdot\nabla w_a
=\frac{U_a^r}{r}w_a,
\quad
U_a=\BS[w_a\mathbf e_\theta],
\]
with initial data
\begin{equation}\label{1.4}
	w_a(0)=w_M(0)+w_{s,a}(0).
\end{equation}
We decompose the vorticity and velocity as
\[
w_a(t)=w_{b,a}(t)+w_{s,a}(t),
\qquad
U_a(t)=v_{b,a}(t)+v_{s,a}(t),
\]
with $w_{b,a}(0)=w_M(0)$.
The corresponding velocities are given by
$
v_{b,a}=\BS[w_{b,a}\mathbf e_\theta],
v_{s,a}=\BS[w_{s,a}\mathbf e_\theta].
$

The next step is to control the interaction between the background flow and the vortex ring.
In what follows, $M$ is fixed and $a$ is sufficiently small.
We first show that the vortex ring has only a small influence on the background flow. More precisely,
\[
\|v_{b,a}(t)-U_M(t)\|_{C^2}\le C_M\Gamma.
\]
Using the leading planar part of the Biot--Savart kernel and high moment estimates for $w_{s,a}$, we further obtain
\begin{equation}\label{1.5}
	\supp w_{s,a}(t)\subset D_{C_Ma^\beta}(X_M(t)),
	\qquad 0<\beta<\gamma/2.
\end{equation}
Moreover, the vortex ring remains separated from the support of the background vorticity throughout $[0,T_M]$.

\subsubsection{Step 2. Vorticity concentration in the vortex ring.}
\begin{figure}[!htb]
	\centering
	\input{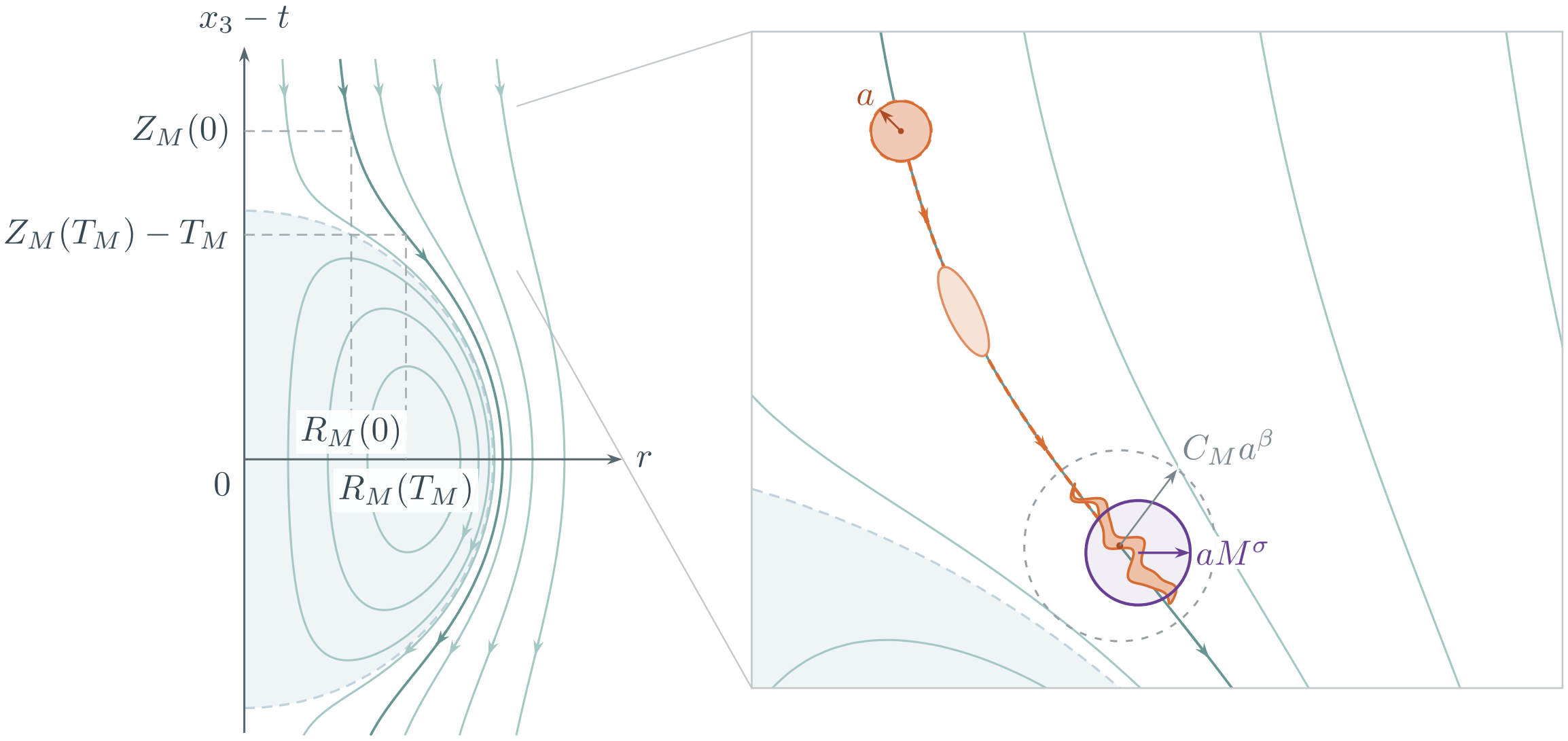}
	\caption{Three cross sections of the vortex ring in the frame translating with Hill's vortex.
		The enlarged view on the right shows the disk $D_{C_Ma^\beta}(X_M(T_M))$ containing the entire vorticity support of the ring and the disk $D_{aM^\sigma}(Y_a)$ containing at least $m\Gamma$ of its circulation.
		The two disks may have different centers and are shown after translation by $-(0,T_M)$.}
	\label{fig3}
\end{figure}

Although incompressibility reduces the cross-sectional area by a factor comparable to $M$ at $T_M$, the support of the vorticity may stretch into thin filaments; see Figure~\ref{fig3}.
The localization estimate \eqref{1.5} is insufficient to establish $L^p$ growth.

To study the concentration of vorticity in the vortex ring on smaller scales, we introduce a logarithmic energy motivated by the singular part of the Green kernel for three-dimensional axisymmetric flows.
Writing $\tilde{x}=(r,z)$ and $\tilde{y}=(r',z')$ for points in $\Pi=(0,\infty)\times\R$, we define
\[
\mathcal L(w_{s,a}(t))
:=\frac1{\Gamma^2}\iint_{\Pi\times\Pi}
\log\frac1{|\tilde{x}-\tilde{y}|}
w_{s,a}(t,\tilde{x})w_{s,a}(t,\tilde{y})
\dd\tilde{x}\dd\tilde{y}.
\]
The logarithmic kernel gives greater weight to pairs of nearby points, so that $\mathcal L$ reflects how concentrated the vorticity is.
At $t=0$, we have $\mathcal L(w_{s,a}(0))=\log(1/a)+\mathcal L(f)$, where $\mathcal L(f)$ is the logarithmic energy of the fixed profile $f$ on $\R^2$.

A useful feature of $\mathcal L$ is that it relates to two quantities where the large terms from $v_{s,a}$  cancel during their evolution.
Let $\psi_{s,a}$ be the streamfunction determined by $w_{s,a}$ through
$
-\operatorname{div}_{r,z}\left(\frac{\nabla_{r,z}\psi_{s,a}}{r}\right)=w_{s,a}.
$
We define the energy $E_a$ and the second radial moment $R_a^2$ by
\[
E_a:=\int_\Pi\psi_{s,a}w_{s,a}\,d\tilde{x},
\qquad
R_a^2:=\frac1\Gamma\int_\Pi r^2w_{s,a}\,d\tilde{x}.
\]
Consequently, only the background velocity $v_{b,a}$ appears in the evolution equations for $E_a$ and $R_a^2$. 
For each fixed $M$, the following relation holds uniformly on $[0,T_M]$ as $a\to0$:
\begin{equation}\label{1.6}
	H_a:=\frac{2\pi E_a}{\Gamma^2R_a}-\log R_a
	=\mathcal L(w_{s,a})+c_*+o(1),
\end{equation}
where $c_*$ is a constant.

A lower bound for $H_a(T_M)-H_a(0)$ is obtained from the accumulated strain of the background velocity $v_{b,a}$ along $X_M$.
Choosing $1<\kappa<\sigma<1/(p-2)$. Then
\begin{equation}\label{1.7}
	\mathcal L(w_{s,a}(T_M))
	\ge\mathcal L(w_{s,a}(0))-\kappa\log M-o(1)
	\ge\log\frac1a-\kappa\log M-C.
\end{equation}
To study concentration on a smaller scale, set $b=aM^\sigma$ and define
\[
Q_b:=\frac1\Gamma\sup_{Y\in\Pi}
\int_{D_b(Y)}w_{s,a}(T_M,\tilde{x})\dd\tilde{x}.
\]
Splitting the logarithmic kernel at scale $b$ and using $\|w_{s,a}(T_M)\|_{L^\infty}\lesssim \Gamma Ma^{-2}$ gives
\[
\mathcal L(w_{s,a}(T_M))
\le\log\frac1a-\sigma\log M
+Q_b\bigl[(\sigma+\tfrac12)\log M+C\bigr]+1.
\]
Since $\sigma>\kappa$, comparison with \eqref{1.7} gives $Q_b\ge m>0$ for sufficiently large $M$ and sufficiently small $a$, where $m$ is independent of $M$ and $a$. Thus, for some $Y_a\in\Pi$,
\[
\int_{D_b(Y_a)}w_{s,a}(T_M,\tilde{x})\dd\tilde{x}\ge m\Gamma.
\]
For sufficiently small $a$, $Y_a$ is close to $X_M(T_M)$ and $D_{2b}(Y_a)$ is disjoint from the support of the background vorticity.

Applying Stokes' theorem and using the upper bound for the initial velocity, we obtain
\[
\frac{\|U_a(T_M)\|_{L^p(\R^3)}}
{\|U_a(0)\|_{L^p(\R^3)}}
\gtrsim mM^{[1-\sigma(p-2)]/p}.
\]
Since $\sigma<1/(p-2)$, by taking $M$ sufficiently large and then $a$ sufficiently small, we can make $\|U_a(T_M)\|_{L^p}$ arbitrarily large relative to $\|U_a(0)\|_{L^p}$.

\subsubsection{Step 3. Norm inflation for the Navier--Stokes equations.}

Using a cutoff argument and standard energy estimates, we obtain smooth compactly supported initial data $U_{a,R}(0)$ for which the $L^p$ norm of the solution $U_{a,R}(T_M)$ can become arbitrarily large relative to $\|U_{a,R}(0)\|_{L^p}$.
Let $V_\nu$ solve the Navier--Stokes equations with viscosity coefficient $\nu>0$ and initial velocity $U_{a,R}(0)$.
For sufficiently small $\nu$, the inviscid limit gives
\[
\sup_{0\le t\le T_M}\|V_\nu(t)-U_{a,R}(t)\|_{H^3(\R^3)}
\le C_{U_{a,R},T_M}\nu .
\]
Consequently, for any $\varepsilon>0$, we can fix $U_{a,R}(t)$ and take $\nu$ sufficiently small so that
\begin{equation}\label{1.8}
	\frac{\|V_\nu(T_M)\|_{L^p}}{\|V_\nu(0)\|_{L^p}}=	\frac{\|V_\nu(T_M)\|_{L^p}}{\|U_{a,R}(0)\|_{L^p}}>2\varepsilon^{-2}.
\end{equation}

Set
\[
u(t,x)=\frac{\lambda}{\nu}V_\nu\left(\frac{\lambda^2t}{\nu},\lambda x\right),
\qquad t_\varepsilon=\frac{\nu T_M}{\lambda^2}.
\]
Then $u$ solves the Navier--Stokes equations with viscosity coefficient $1$.
Since $p<3$, taking $\nu$ sufficiently small and choosing $\lambda$ suitably proves Theorem~\ref{thm1.1}. 

\medskip

\noindent\textbf{Notation.}
Throughout the paper, $\Pi=(0,\infty)\times\R$ and $\overline{\Pi}=[0,\infty)\times\R$ denote the open and closed half planes, respectively.
For $x\in\R^3$, we write $\tilde{x}=(r,z)=((x_1^2+x_2^2)^{1/2},x_3)$, and similarly $\tilde{y}=(r',z')$ for $y\in\R^3$.
For an axisymmetric function $q$ on $\R^3$, we write $\supp q$ for its support in $\R^3$ and $\supp_{r,z}q$ for its projection onto $\overline{\Pi}$. For the azimuthal vorticity $w=w(r,z)$, we take $\supp w$ in the meridional half-plane.

We write $D_b(X)$ for the open disk of radius $b$ centered at $X\in\R^2$, and $B_b(x)$ for the open ball of radius $b$ centered at $x\in\R^3$, with $B_b=B_b(0)$. We set $\BS=\operatorname{curl}(-\Delta)^{-1}$, $\sym A=(A+A^\top)/2$, and $\log_+s=\max\{\log s,0\}$. For a real symmetric matrix $S$, $\lambda_{\max}(S)$ denotes its largest eigenvalue.

For nonnegative $X$ and $Y$, we write $X\gtrsim Y$ if $X\ge cY$ for some $c>0$, and $X\sim Y$ if both $X\gtrsim Y$ and $Y\gtrsim X$. Constants may change from line to line, with their dependence indicated by subscripts or clear from context. In particular, $C_M$ may depend on $M$ and other fixed parameters, but not on $a$.

\noindent\textbf{Organization of the paper.}
Section~\ref{prelim} collects some preliminaries.
Section~\ref{expansion} constructs an expanding vortex ring and proves that its circulation remains concentrated.
Section~\ref{proof} shows that the $L^p$ norm of the velocity field for the Euler equations can grow arbitrarily large and uses this growth to prove norm inflation for the Navier--Stokes equations.

\section{Preliminaries}\label{prelim}
We consider the three-dimensional incompressible Euler equations:
\begin{equation}\label{Euler}
 \begin{cases}
  \partial_tu+(u\cdot\nabla)u+\nabla P=0,\\
  \nabla\cdot u=0,\\
  u|_{t=0}=u_0.
 \end{cases}
\end{equation}

\subsection{Axisymmetric solutions without swirl}
Let $x=(x_1,x_2,x_3)\in\R^3$, and write
$r=(x_1^2+x_2^2)^{1/2}$ and $z=x_3$.
For $r>0$, the cylindrical unit vectors are
\[
\mathbf e_r=\frac{1}{r}(x_1,x_2,0),\quad
\mathbf e_\theta=\frac{1}{r}(-x_2,x_1,0),\quad
\mathbf e_z=(0,0,1).
\]
For axisymmetric swirl-free flow, the velocity and vorticity are given by
\[
u=u^r(t,r,z)\mathbf e_r+u^z(t,r,z)\mathbf e_z,
\quad
\Omega=\operatorname{curl}u=w(t,r,z)\mathbf e_\theta,
\]
where $w=\partial_z u^r-\partial_r u^z$.
Then the vorticity equation for swirl-free axisymmetric flow of \eqref{Euler} becomes
\[
(\partial_t+u^r\partial_r+u^z\partial_z)w
=\frac{u^r}{r}w,
\]
while incompressibility requires
\begin{equation}\label{2.2}
	\partial_r(ru^r)+\partial_z(ru^z)=0.
\end{equation}
It follows that $q=w/r$ satisfies the transport equation
\begin{equation}\label{2.3}
	\partial_tq+u^r\partial_rq+u^z\partial_zq=0.
\end{equation}

For a smooth compactly supported divergence-free
vorticity field $\Omega:\R^3\to\R^3$,
the three-dimensional Biot--Savart operator
recovers the velocity through
\begin{equation}\label{Biot-Savart}
	u(x)=\BS[\Omega](x)
	=\operatorname{curl}(-\Delta)^{-1}\Omega(x)
	=\frac{1}{4\pi}\int_{\R^3}
	\frac{\Omega(y)\times(x-y)}{|x-y|^3}\dd y.
\end{equation}

For $x,y\in\mathbb R^3$, write $\tilde x=(r,z)$ and $\tilde y=(r',z')$ on $\Pi$.
By the incompressibility condition \eqref{2.2}, there is a streamfunction $\psi=\psi(r,z)$, normalized by $\psi(0,z)=0$, such that
\[
u^r=-\frac{\partial_z\psi}{r},
\quad
u^z=\frac{\partial_r\psi}{r}.
\]
Hence
\[
w=-\operatorname{div}_{r,z}
\left(\frac{\nabla_{r,z}\psi}{r}\right).
\]
Using the identity
$(\psi/r)\mathbf e_\theta
=(-\Delta)^{-1}(w\mathbf e_\theta)$
together with the three-dimensional Newtonian potential in cylindrical coordinates, we obtain
\[
\psi(r,z)
=\frac{r}{4\pi}
\int_{\Pi}\int_0^{2\pi}
\frac{r'\cos\theta\,w(r',z')}
{\sqrt{|\tilde{x}-\tilde{y}|^2+2rr'(1-\cos\theta)}}
\dd\theta\dd r'\dd z'.
\]
By symmetry in $\theta$, this reduces to
\[
\psi(\tilde{x})=\int_{\Pi}
G(\tilde{x},\tilde{y})w(\tilde{y})\dd \tilde{y},
\]
where

\begin{equation}\label{2.5}
	G(\tilde{x},\tilde{y})=\frac{\sqrt{rr'}}{2\pi}
F\left(\frac{|\tilde{x}-\tilde{y}|^2}{rr'}\right),
\quad
F(s)=\int_0^\pi
\frac{\cos\theta}{(s+2-2\cos\theta)^{1/2}}
\dd\theta.
\end{equation}

For the function $F$ in \eqref{2.5}, Gallay and \v{S}ver\'ak \cite{GS15} prove that, as $s\to0$,
\begin{equation}\label{2.6}
 F(s)=\log\frac8{\sqrt{s}}-2+O(s|\log s|),
 \qquad F'(s)=-\frac1{2s}+O(1+|\log s|).
\end{equation}
Substituting $s=|\tilde{x}-\tilde{y}|^2/(rr')$ into $F(s)$ and using
$G(\tilde{x},\tilde{y})=\frac{\sqrt{rr'}}{2\pi}F(s)$, we obtain, on any fixed compact subset of $\Pi$,
\begin{equation}\label{Green-kernel}
	2\pi G(\tilde{x},\tilde{y})
	=\sqrt{rr'}
	\left[
	\log\frac1{|\tilde{x}-\tilde{y}|}
	+\frac12\log(rr')+c_*
	\right]
	+\mathcal R(\tilde{x},\tilde{y}),
\end{equation}
where $c_*=\log8-2$. 
For \(r\) bounded away from zero, there are constants \(c,C>0\) such that
\[
c|\tilde{x}-\tilde{y}|^2\le s\le C|\tilde{x}-\tilde{y}|^2,
\qquad
|\nabla_{\tilde{x},\tilde{y}}s|\le C|\tilde{x}-\tilde{y}|.
\]
Substituting these two bounds into \eqref{2.6}, we obtain, uniformly on compact subsets of \(\Pi\) as \(|\tilde{x}-\tilde{y}|\to0\),
\begin{equation}\label{2.8}
	\begin{aligned}
		|\mathcal R(\tilde{x},\tilde{y})|
		\le C|\tilde{x}-\tilde{y}|^2(1+|\log|\tilde{x}-\tilde{y}||),\\
		|\nabla_{\tilde{x},\tilde{y}}\mathcal R(\tilde{x},\tilde{y})|
		\le C|\tilde{x}-\tilde{y}|(1+|\log|\tilde{x}-\tilde{y}||).
	\end{aligned}
\end{equation}

The axisymmetric Biot--Savart kernel on $\Pi$ is given by
\[
K_{\rm axi}(\tilde{x},\tilde{y})
=\frac1r
\bigl(-\partial_zG(\tilde{x},\tilde{y}),\partial_rG(\tilde{x},\tilde{y})\bigr),
\]
so that
\[
(u^r,u^z)(\tilde{x})
=\int_{\Pi}
K_{\rm axi}(\tilde{x},\tilde{y})w(\tilde{y})\,d\tilde{y}.
\]
Differentiating the logarithmic term in \eqref{Green-kernel} produces the leading singular contribution $\sqrt{r'/r}\,K_2(\tilde{x}-\tilde{y})$, where
\[
K_2(\tilde{x}-\tilde{y})
=\frac{(z-z',\,r'-r)}{2\pi|\tilde{x}-\tilde{y}|^2}
\]
is the planar Biot--Savart kernel. 
Since $\sqrt{r'/r}-1=O(|\tilde{x}-\tilde{y}|)$ locally away from the axis, \eqref{Green-kernel} and \eqref{2.8} imply that, uniformly on compact subsets of $\Pi$ as $\tilde{x}\to\tilde{y}$,
\begin{equation}\label{2.9}
	K_{\rm axi}(\tilde{x},\tilde{y})
	=K_2(\tilde{x}-\tilde{y})
	+O\bigl(1+\log_+(1/|\tilde{x}-\tilde{y}|)\bigr).
\end{equation}

The following lemma gives global smooth solutions of the Euler equations for axisymmetric initial data without swirl.
\begin{lemma}\label{lem2.1}
	Let $q_0\in C_c^\infty(\mathbb R^3)$ be axisymmetric, and set
	$\Omega_0=q_0(-x_2,x_1,0)$ and $u_0=\BS[\Omega_0]$, with $\BS$ as in \eqref{Biot-Savart}.
	Then \eqref{Euler} with $u(0)=u_0$ has a unique global solution in $C([0,\infty);H^s(\mathbb R^3))$ for every $s>5/2$.
The solution is smooth, axisymmetric, swirl-free and its vorticity is compactly supported at each finite time.
\end{lemma}

\begin{proof}
	If $q_0\equiv0$, the conclusion is immediate. Hence we assume $q_0\not\equiv0$. 
	Since $\Omega_0\in C_c^\infty$, we have $u_0\in H^s(\mathbb R^3)$ for every $s>5/2$. Standard local well-posedness theory gives a unique local solution $u(t)$ that is axisymmetric and swirl-free.
	
	By \eqref{2.3} and incompressibility, the $L^1$ and $L^\infty$ norms of $q$ are conserved:
	\[
	\|q(t)\|_{L^1}=\|q_0\|_{L^1},
	\quad
	\|q(t)\|_{L^\infty}=\|q_0\|_{L^\infty}.
	\]
	Set $S(t):=\sup_{x\in\supp q(t)}|x|.$
	Since $|\Omega|=r|q|$ and $r\le S(t)$ on $\operatorname{supp}q(t)$, we have
	\[
	\|\Omega(t)\|_{L^1}+\|\Omega(t)\|_{L^\infty}
	\le C_{q_0}S(t).
	\]
	
Splitting the Biot--Savart integral in \eqref{Biot-Savart} into near and far regions and optimizing the splitting radius, we obtain
	\begin{equation}\label{2.10}
		\|u(t)\|_{L^\infty}
		\le C\|\Omega(t)\|_{L^1}^{1/3}
		\|\Omega(t)\|_{L^\infty}^{2/3}
		\le C_{q_0}S(t).
	\end{equation}
	By the transport equation \eqref{2.3}, \(S(t)\) satisfies
	\[
	S(t)\le S(0)+\int_0^t\|u(s)\|_{L^\infty}\,ds
	\le S(0)+C_{q_0}\int_0^tS(s)\,ds.
	\]
Gr\"onwall's inequality yields
	\[
	S(t)\le S(0)e^{C_{q_0}t}.
	\]
	If the maximal lifespan $T_*$ were finite, the preceding bounds would give $\int_0^{T_*}\|\Omega(t)\|_{L^\infty}\dd t<\infty$, contradicting the Beale--Kato--Majda continuation criterion \cite{BKM}. Hence the solution is global in $H^s$ for every $s>5/2$, and persistence of higher regularity yields global smoothness.
\end{proof}

\subsection{Harmonic estimates}

The following two lemmas from \cite{GT} provide local control of harmonic functions.

\begin{lemma}
	\label{lem2.2}
	Let $\Omega\subset\mathbb R^3$ be open and
	$f\in C^2(\Omega)$ satisfy $\Delta f\ge0$.
	Then, for every $\overline{B_R(x_0)}\subset\Omega$,
	\[
	f(x_0)\le\frac{1}{|B_R|}
	\int_{B_R(x_0)}f(x)\dd x.
	\]
\end{lemma}

\begin{lemma}
	\label{lem2.3}
	Let $h$ be harmonic in $B_R(x_0)$.
	For every integer $k\ge0$ and $0<\rho<R$,
	\[
	\|\nabla^k h\|_{L^\infty(B_\rho(x_0))}
	\le C_k(R-\rho)^{-k}
	\|h\|_{L^\infty(B_R(x_0))}.
	\]
\end{lemma}

\subsection{Circulation and concentration}
We begin with a lower bound for $\|u\|_{L^p(\R^3)}$ based on Stokes' theorem.

\begin{lemma}
	\label{Stokes}
	Let $u$ be a smooth axisymmetric velocity field on $\R^3$, and let $w=\partial_z u^r-\partial_r u^z$ be the angular component of its vorticity. Then, for any $X=(R,Z)\in\Pi$, $1<p<\infty$, and $0<b<R/4$,
	\[
	\|u\|_{L^p(\mathbb R^3)}^p
	\ge c_pR\int_b^{2b}\rho^{1-p}
	\left|
	\int_{D_\rho(X)}w\,dr\,dz
	\right|^p d\rho,
	\]
where $c_p>0$ is independent of $X$, $b$, and $u$.
\end{lemma}

\begin{proof}
	For each $\rho\in[b,2b]$, Stokes' theorem and H\"older's inequality yield
\begin{equation}\label{2.11}
\begin{aligned}
			\left|\int_{D_\rho(X)}w\dd r\dd z\right|^p
		=\left|	\int_{\partial D_\rho(X)}	(u^r\dd r+u^z\dd z)\right|^p
		&\le\left(\int_{\partial D_\rho(X)}|(u^r,u^z)|\dd s\right)^p\\
		&\le(2\pi\rho)^{p-1}
		\int_{\partial D_\rho(X)}|(u^r,u^z)|^p\dd s.
\end{aligned}
\end{equation}

Since $2b<R/2$, we have $r>R/2$ on $D_{2b}(X)$. Integrating over the annulus $D_{2b}(X)\setminus D_b(X)$ and using axisymmetry, we obtain
\begin{equation}\label{2.12}
	\|u\|_{L^p(\R^3)}^p=2\pi\int_\Pi|u(r,z)|^p r\,dr\,dz\ge\pi R\int_b^{2b}\int_{\partial D_\rho(X)}|u|^p\,ds\,d\rho.
\end{equation}
Here $|u|^2=|u^r|^2+|u^\theta|^2+|u^z|^2$. Since $|(u^r,u^z)|\le |u|$, inserting \eqref{2.11} into \eqref{2.12} completes the proof of the lemma.
\end{proof}

To measure the concentration of circulation, we introduce the logarithmic interaction energy. The next lemma shows that this energy is controlled by the largest fraction of the circulation that a disk can contain.
\begin{lemma}\label{log-bound}
	Let $b>0$ and $0\le w\in L^1(\R^2)\cap L^\infty(\R^2)$,
	with $\Gamma:=\int_{\R^2}w\dd\tilde{x}>0$.
	Define
	\[
	\mathcal L(w)=\frac1{\Gamma^2}
	\iint_{\R^2\times\R^2}
	\log\frac1{|\tilde{x}-\tilde{y}|}
	w(\tilde{x})w(\tilde{y})
	\dd\tilde{x}\dd\tilde{y},
	\]
	assuming that the integral is well defined, and set
	\[
	Q_b=\frac1\Gamma\sup_{\tilde{x}\in\R^2}
	\int_{D_b(\tilde{x})}w(\tilde{y})\dd\tilde{y}.
	\]
	Then
	\begin{equation}\label{2.13}
		\mathcal L(w)\le\log\frac1b
		+Q_b\left[
		\log\left(b\sqrt{\frac{\pi\|w\|_\infty}{\Gamma Q_b}}\right)
		+\frac12\right].
	\end{equation}
	In particular,
	\begin{equation}\label{2.14}
		\mathcal L(w)\le\log\frac1b
		+Q_b\log\left(b\sqrt{\frac{\pi\|w\|_\infty}{\Gamma}}\right)+1.
	\end{equation}
\end{lemma}

\begin{proof}
	Since $\int_{\R^2}w\dd\tilde{x}=\Gamma$ and $\log(b/|\tilde{x}-\tilde{y}|)\le0$ for $|\tilde{x}-\tilde{y}|\ge b$, we have
	\begin{equation}\label{2.15}
		\mathcal L(w)\le\log\frac1b+\frac1{\Gamma^2}\iint_{|\tilde{x}-\tilde{y}|<b}\log\frac b{|\tilde{x}-\tilde{y}|}w(\tilde{x})w(\tilde{y})\dd\tilde{x}\dd\tilde{y}.
	\end{equation}
	Fix $\tilde{x}\in\R^2$. For $\tilde{y}\in D_b(\tilde{x})$,
	\[
	\log\frac b{|\tilde{x}-\tilde{y}|}
	=\int_0^\infty\mathbf 1_{D_{be^{-t}}(\tilde{x})}(\tilde{y})\dd t.
	\]
	Since $D_{be^{-t}}(\tilde{x})\subset D_b(\tilde{x})$ for $t\ge0$, we have
	\[
	\frac1\Gamma\int_{D_{be^{-t}}(\tilde{x})}
	w(\tilde{y})\dd\tilde{y}
	\le\min\left\{Q_b,\frac{\pi b^2\|w\|_\infty}{\Gamma}e^{-2t}\right\}.
	\]
	Tonelli's theorem then gives
	\begin{equation}\label{2.16}
		\begin{aligned}
			\frac1\Gamma\int_{D_b(\tilde{x})}\log\frac b{|\tilde{x}-\tilde{y}|}w(\tilde{y})\dd\tilde{y}
			&=\frac1\Gamma\int_0^\infty\int_{D_{be^{-t}}(\tilde{x})}w(\tilde{y})\dd\tilde{y}\dd t\\
			&\le\int_0^\infty\min\left\{Q_b,\frac{\pi b^2\|w\|_\infty}{\Gamma}e^{-2t}\right\}\dd t.
		\end{aligned}
	\end{equation}
	Since $0<Q_b\le\pi b^2\|w\|_\infty/\Gamma$, set
	\[
	t_*:=\log\left(b\sqrt{\frac{\pi\|w\|_\infty}{\Gamma Q_b}}\right)\ge0.
	\]
	Splitting the integral in \eqref{2.16} at $t_*$ gives
	\[
	\begin{aligned}
		\int_0^\infty\min\left\{Q_b,\frac{\pi b^2\|w\|_\infty}{\Gamma}e^{-2t}\right\}\dd t
		&=Q_bt_*+\frac{\pi b^2\|w\|_\infty}{\Gamma}\int_{t_*}^\infty e^{-2t}\dd t\\
		&=Q_b\left[\log\left(b\sqrt{\frac{\pi\|w\|_\infty}{\Gamma Q_b}}\right)+\frac12\right].
	\end{aligned}
	\]
	Multiplying \eqref{2.16} by $w(\tilde{x})/\Gamma$, integrating over $\tilde{x}$, and substituting into \eqref{2.15} proves \eqref{2.13}.
	
	Finally, $Q_b(1-\log Q_b)\le1$ for $0<Q_b\le1$, so \eqref{2.13} yields
	\[
	\begin{aligned}
		\mathcal L(w)
		&\le\log\frac1b+Q_b\log\left(b\sqrt{\frac{\pi\|w\|_\infty}{\Gamma}}\right)+\frac{Q_b}{2}(1-\log Q_b)\\
		&\le\log\frac1b+Q_b\log\left(b\sqrt{\frac{\pi\|w\|_\infty}{\Gamma}}\right)+\frac12,
	\end{aligned}
	\]
	which proves \eqref{2.14}.
\end{proof}

\section{Expansion of a thin vortex ring}
\label{expansion}

We construct a smooth background solution of the Euler equations that drives the radial expansion of a thin vortex ring. To control the spread of vorticity within the cross section during the expansion, we introduce a logarithmic energy and establish a lower bound for it.

\subsection{A smooth background for radial expansion}
Hill's spherical vortex is a traveling wave solution of the Euler equations. Its relative vorticity and vorticity vector are given by
\begin{equation}\label{3.1}
	q_H(t,x)=\frac{15}{2}
	\mathbf1_{\{|x-t\mathbf e_z|<1\}},
	\quad
	\Omega_H(t,x)=q_H(t,x)(-x_2,x_1,0).
\end{equation}
Let $U_H=\BS[\Omega_H]$. In the translating coordinates $\zeta=x_3-t$ and $\rho=(r^2+\zeta^2)^{1/2}$, the velocity
$V(r,\zeta)=U_H(t,r,\zeta+t)-\mathbf e_z$ is steady.
The streamfunction $\Psi$ associated with $V$ satisfies
\[
V^r=-\frac{\partial_\zeta\Psi}{r},\qquad V^z=\frac{\partial_r\Psi}{r}.
\]
The streamfunction is given by
\[
\Psi(r,\zeta)=
\begin{cases}
	\dfrac34r^2(1-\rho^2),&\rho\le1,\\[2mm]
	\dfrac12r^2(\rho^{-3}-1),&\rho>1,
\end{cases}
\]
see \cite{Choi24}.
In particular, the velocity is continuous across the sphere.
In the exterior region $\rho>1$, the velocity is given by
\begin{equation}\label{Hill-flow}
	\begin{aligned}
		V^r&=-\frac{\partial_\zeta\Psi}{r}=\frac{3r\zeta}{2\rho^5},\\
		V^z&=\frac{\partial_r\Psi}{r}=\frac{\zeta^2-r^2/2}{\rho^5}-1.
	\end{aligned}
\end{equation}
As $(r,\zeta)\to(0,1)$ from the exterior, \eqref{Hill-flow} gives
\[
\nabla_{r,\zeta}V\longrightarrow
\begin{pmatrix}
	3/2&0\\
	0&-3
\end{pmatrix},
\qquad
\frac{V^r}{r}\longrightarrow\frac32.
\]
By continuity, for every $\kappa_0>1$ there exists a sufficiently small exterior neighborhood of $(0,1)$ such that
\begin{equation}\label{3.3}
	\frac{V^r}{r}>0,\qquad
	0<\lambda_{\max}(\sym\nabla_{r,\zeta}V)
	\le\kappa_0\frac{V^r}{r}.
\end{equation}

\begin{proposition}[A background for radial expansion]\label{prop3.1}
	For every $\kappa>1$ and $M\ge2$, there exist a global smooth axisymmetric solution $U_M$ of the Euler equations \eqref{Euler} without swirl, with finite energy and smooth compactly supported relative vorticity $q_M$, a time $T_M>0$, and a trajectory $X_M=(R_M,Z_M):[0,T_M]\to\Pi$ satisfying
	\[
	\frac{\mathrm d X_M}{\mathrm dt}(t)=(U_M^r,U_M^z)(t,X_M(t)).
	\]
	The radial coordinate satisfies
	\begin{equation}\label{3.4}
		\frac12MR_M(0)\le R_M(T_M)\le2MR_M(0),
	\end{equation}
	and
	\begin{equation}\label{3.5}
		\frac12R_M(0)\le R_M(t)\le2MR_M(0),\qquad 0\le t\le T_M.
	\end{equation}
	Writing $w_M=rq_M$, we have
	\begin{equation}\label{3.6}
		\inf_{0\le t\le T_M}\operatorname{dist}\bigl(X_M(t),\{r=0\}\cup\supp w_M(t)\bigr)>0.
	\end{equation}
Moreover, the largest eigenvalue of $\sym\nabla_{r,z}U_M$ satisfies
	\begin{equation}\label{3.7}
		\begin{gathered}
			\lambda_{\max}(\sym\nabla_{r,z}U_M)(t,X_M(t))>0,\qquad 0\le t\le T_M,\\
			J_M:=\int_0^{T_M}\lambda_{\max}(\sym\nabla_{r,z}U_M)(t,X_M(t))\dd t\le\kappa\log M.
		\end{gathered}
	\end{equation}
\end{proposition}

The velocity of Hill's vortex is Lipschitz but not smooth across the boundary of its vorticity support. The following lemma shows that Hill's vortex can be approximated by smooth solutions of the Euler equations, with convergence in $L^2\cap L^\infty$ uniformly on finite time intervals and uniform convergence of all spatial derivatives on $|x-t\mathbf e_z|\ge1+\delta$ for each fixed $\delta>0$.

\begin{lemma}\label{lem3.2}
	Let $U_H=\BS[\Omega_H]$ be the velocity of Hill's spherical vortex, with $\Omega_H$ given by \eqref{3.1}. Fix $T>0$. 
	Then there exists a sequence $\{U_n\}_{n\ge2}$ of global smooth solutions of the Euler equations \eqref{Euler}, axisymmetric and without swirl, such that each $U_n$ has finite energy and smooth compactly supported vorticity $\Omega_n=\nabla\times U_n$, and
	\begin{equation}\label{3.8}
		\sup_{0\le t\le T}\left(\|U_n(t)-U_H(t)\|_{L^2(\R^3)}+\|U_n(t)-U_H(t)\|_{L^\infty(\R^3)}\right)\to0\quad\text{as }n\to\infty.
	\end{equation}
	Moreover,
	\begin{equation}\label{3.9}
		\sup_{0\le t\le T}\sup_{x\in\supp\Omega_n(t)}\operatorname{dist}\bigl(x,\overline{B_1(t\mathbf e_z)}\bigr)\to0\quad\text{as }n\to\infty.
	\end{equation}
	For every $\delta>0$ and integer $k\ge0$,
	\begin{equation}\label{3.10}
		\sup_{0\le t\le T}\|\nabla^k(U_n-U_H)(t)\|_{L^\infty(\R^3\setminus B_{1+\delta}(t\mathbf e_z))}\to0\quad\text{as }n\to\infty.
	\end{equation}
\end{lemma}

\begin{proof}
	For each integer $n\ge2$, choose a radial function $q_{n,0}\in C_c^\infty(\R^3)$ such that
	\[
	0\le q_{n,0}\le\frac{15}{2},\quad q_{n,0}=\frac{15}{2}\ \text{on }B_{1-1/n},\quad \supp q_{n,0}\subset B_{1+1/n}.
	\]
	Set $\Omega_{n,0}=q_{n,0}(-x_2,x_1,0)$ and $U_n(0)=\BS[\Omega_{n,0}]$. By Lemma~\ref{lem2.1}, each $U_n$ is a global smooth solution of \eqref{Euler}. Writing $\Omega_n=q_n(-x_2,x_1,0)$, we have $q_n(0)=q_{n,0}$.

By \eqref{2.3} and incompressibility, the $L^1(\mathbb R^3)$ and $L^\infty(\mathbb R^3)$ norms of $q_n$ are conserved. In particular,
\[
\|q_n(t)\|_{L^1}=\|q_{n,0}\|_{L^1}\le C,\quad
\|q_n(t)\|_{L^\infty}=\|q_{n,0}\|_{L^\infty}\le C,
\]
with constants independent of \(n\ge2\) and \(t\ge0\). Define
\(S_n(t):=\sup_{x\in\supp q_n(t)}|x|\).
Since \(|\Omega_n(t,x)|=r|q_n(t,x)|\le S_n(t)|q_n(t,x)|\), estimate \eqref{2.10} yields \(\|U_n(t)\|_{L^\infty}\le CS_n(t)\). Because the support of \(q_n\) is transported by the flow, \(S_n(t)\) satisfies
\[
S_n(t)\le S_n(0)+\int_0^t\|U_n(s)\|_{L^\infty}\dd s
\le 2+C\int_0^t S_n(s)\dd s.
\]
Gronwall's inequality then gives \(S_n(t)\le C_T\) for \(0\le t\le T\).
Consequently,
	\[
	\sup_{n\ge2}\sup_{0\le t\le T}\left(\|\Omega_n(t)\|_{L^1}+\|\Omega_n(t)\|_{L^\infty}\right)\le C_T.
	\]

Since $\Omega_{n,0}\to\Omega_H(0)$ in $L^1(\R^3)\cap L^2(\R^3)$ as $n\to\infty$, the Hardy--Littlewood--Sobolev inequality and interpolation give
	\[
	\|\BS[\omega]\|_{L^2}\le C\|\omega\|_{L^{6/5}}\le C\|\omega\|_{L^1}^{2/3}\|\omega\|_{L^2}^{1/3}.
	\]
	Hence $\|U_n(0)-U_H(0)\|_{L^2}\to0$ as $n\to\infty$. The velocity of Hill's vortex is given by
	\[
	(U_H^r,U_H^z)=
	\begin{cases}
		\left(\dfrac{3r\zeta}{2},\,\dfrac52-3r^2-\dfrac32\zeta^2\right),&\rho<1,\\[2mm]
		\left(\dfrac{3r\zeta}{2\rho^5},\,\dfrac{\zeta^2-r^2/2}{\rho^5}\right),&\rho>1.
	\end{cases}
	\]
The two pieces match across \(\rho=1\). Since \(U_H=O(\rho^{-3})\), \(\nabla U_H=O(\rho^{-4})\) as \(\rho\to\infty\), and \(\partial_tU_H=-\partial_3U_H\), it follows that for every \(T>0\),
\[
U_H\in L^\infty(0,T;H^1(\R^3)\cap W^{1,\infty}(\R^3)),\qquad
\partial_tU_H\in L^\infty(0,T;L^2(\R^3)).
\]
The associated pressure is
\[
P_H(t,x)=-\frac12|U_H(t,x)-\mathbf e_z|^2-q_H(t,x)\Psi(r,x_3-t)+\frac12.
\]
For \(\rho\ne1\),
\[
V\times\Omega_H=-q_H\nabla\Psi
=\nabla(P_H+|V|^2/2).
\]
Since \(\Psi=0\) on \(\rho=1\) and \(U_H\) is continuous across the sphere, \(P_H\) is continuous there as well. Hence \(U_H\) solves \eqref{Euler} in the sense of distributions, and \(\nabla P_H\in L^\infty(0,T;L^2(\R^3))\).

Set \(v_n=U_n-U_H\). Subtract the Euler equations for \(U_n\) and \(U_H\), take the \(L^2\) inner product with \(v_n\), and use incompressibility. This gives
\[
\frac12\frac{\dd}{\dd t}\|v_n(t)\|_2^2
=-\int_{\R^3}v_n\cdot((v_n\cdot\nabla)U_H)\dd x
\le\|\nabla U_H(t)\|_\infty\|v_n(t)\|_2^2.
\]
By Gr\"onwall's inequality,
\begin{equation}\label{3.11}
	\sup_{0\le t\le T}\|v_n(t)\|_2^2
	\le\|v_n(0)\|_2^2\exp\left(2\int_0^T\|\nabla U_H(s)\|_\infty\dd s\right)
	\to0\quad\text{as }n\to\infty.
\end{equation}
Since \(\Omega_n\) is uniformly bounded in \(L^1\cap L^\infty\), we have \(\|\Omega_n(t)\|_6\le C_T\) on \([0,T]\). The explicit vorticity \eqref{3.1} gives the same bound for \(\Omega_H\). Since \(\nabla\BS\) is bounded on \(L^6(\R^3)\), the Gagliardo--Nirenberg inequality yields
\[
\|v_n(t)\|_\infty
\le C\|v_n(t)\|_2^{1/4}\|\nabla v_n(t)\|_6^{3/4}
\le C_T\|v_n(t)\|_2^{1/4}.
\]
The uniform \(L^2\) convergence in \eqref{3.11} now proves \eqref{3.8}.

Let \(\Phi_n\) and \(\Phi_H\) be the flow maps of \(U_n\) and \(U_H\), respectively, with \(\Phi_n(0,x)=\Phi_H(0,x)=x\). Since \(U_H\) is Lipschitz, \eqref{3.8} and Gr\"onwall's inequality give
\[
\sup_{0\le t\le T}\|\Phi_n(t)-\Phi_H(t)\|_{L^\infty(\R^3)}
\le C_T\sup_{0\le t\le T}\|U_n(t)-U_H(t)\|_{L^\infty}
\to0\quad\text{as }n\to\infty.
\]
By \eqref{Hill-flow}, \(rV^r+\zeta V^z=0\) on \(\rho=1\), so \(\Phi_H(t,\overline{B_1})=\overline{B_1(t\mathbf e_z)}\). Since \(\supp q_{n,0}\subset B_{1+1/n}\), we have
\[
\begin{aligned}
	\sup_{0\le t\le T}\sup_{x\in\supp\Omega_n(t)}
	\operatorname{dist}\bigl(x,\overline{B_1(t\mathbf e_z)}\bigr)
	&\le\frac1n\exp\left(\int_0^T\|\nabla U_H(s)\|_{L^\infty}\dd s\right)
	+\sup_{0\le t\le T}\|\Phi_n(t)-\Phi_H(t)\|_{L^\infty(\R^3)}\\
	&\le\frac{C_T}{n}
	+\sup_{0\le t\le T}\|\Phi_n(t)-\Phi_H(t)\|_{L^\infty(\R^3)}
	\to0\qquad\text{as }n\to\infty,
\end{aligned}
\]
which proves \eqref{3.9}.
	
Fix $\delta>0$ and an integer $k\ge0$. By \eqref{3.9}, for all sufficiently large $n$, both $\Omega_n(t)$ and $\Omega_H(t)$ vanish in $B_{\delta/4}(x)$ whenever $0\le t\le T$ and $|x-t\mathbf e_z|\ge1+\delta$. Thus $v_n(t)=U_n(t)-U_H(t)$ is harmonic in $B_{\delta/4}(x)$. Since $\Delta|v_n|^2=2|\nabla v_n|^2\ge0$ and $B_{\delta/16}(y)\subset B_{\delta/4}(x)$ for $y\in B_{3\delta/16}(x)$, Lemma~\ref{lem2.2} gives
\[
\|v_n(t)\|_{L^\infty(B_{3\delta/16}(x))}^2\le C\delta^{-3}\|v_n(t)\|_{L^2(B_{\delta/4}(x))}^2.
\]
Applying Lemma~\ref{lem2.3} to $v_n(t)$, we obtain
\begin{equation}\label{3.12}
	\begin{aligned}
		|\nabla^k v_n(t,x)|
		\le C_k\delta^{-k}\|v_n(t)\|_{L^\infty(B_{3\delta/16}(x))}
		&\le C_k\delta^{-k-3/2}\|v_n(t)\|_{L^2(B_{\delta/4}(x))}\\
		&\le C_{k,\delta}\|v_n(t)\|_{L^2(\R^3)}.
	\end{aligned}
\end{equation}
Taking the supremum over $0\le t\le T$ and $|x-t\mathbf e_z|\ge1+\delta$ in \eqref{3.12} and applying \eqref{3.11} yields \eqref{3.10}.
\end{proof}

\begin{proof}[Proof of Proposition~\ref{prop3.1}]
Fix $1<\kappa_0<\kappa$. By \eqref{3.3}, choose $\eta\in(0,1)$ and $\delta_*>0$ sufficiently small and define
\begin{equation}\label{3.13}
	\mathcal H:=\{(r,\zeta)\in\Pi:0<r\le\eta,\ \zeta>0,\ 1<\rho\le1+\delta_*\}.
\end{equation}
Then, for all $(r,\zeta)\in\mathcal H$,
\begin{equation}\label{3.14}
	0<\lambda_{\max}\bigl(\sym\nabla_{r,\zeta}V(r,\zeta)\bigr)\le\kappa_0\frac{V^r(r,\zeta)}r.
\end{equation}
For each $M\ge2$, set $R_M(0)=\eta/M$, so that $M R_M(0)=\eta$.
On $\mathcal H$ we have $\sqrt{1-\eta^2}\le\zeta\le\rho$, and \eqref{Hill-flow} yields
\begin{equation}\label{3.15}
	\frac{3\sqrt{1-\eta^2}}{2(1+\delta_*)^5}
	\le\frac{V^r}{r}=\frac{3\zeta}{2\rho^5}\le\frac32.
\end{equation}
Thus $c\le V^r/r\le C$ on $\mathcal H$, with constants $0<c\le C$ independent of $M$.

In the translating frame, let \(X_H(t)=(r(t),\zeta(t))\) solve
\(\frac{\mathrm d X_H}{\mathrm dt}=(V^r,V^z)(X_H)\), with initial condition
\begin{equation}\label{3.16}
	X_H(0)=\left(R_M(0),\sqrt{(1+\delta_*)^2-R_M(0)^2}\right).
\end{equation}
Since \(\Psi(X_H(0))<0\) and \(\Psi=0\) on \(\rho=1\), and since \(\Psi\) is conserved along \(X_H\), the trajectory \(X_H\) stays in the exterior. Using the exterior formula for \(\Psi\), we obtain
\begin{equation}\label{3.17}
	r(t)^2(1-\rho(t)^{-3})=R_M(0)^2\bigl(1-(1+\delta_*)^{-3}\bigr).
\end{equation}
As long as $R_M(0)\le r(t)\le\eta$, \eqref{3.17} gives
\begin{equation}\label{3.18}
	1<\left(1-\frac{1-(1+\delta_*)^{-3}}{M^2}\right)^{-1/3}\le\rho(t)\le1+\delta_*.
\end{equation}
Since $\zeta(t)^2=\rho(t)^2-r(t)^2\ge1-\eta^2>0$ and $\zeta(0)>0$, the trajectory remains in $\mathcal H$ until $r(t)=\eta$.

Since $V^r/r\ge c>0$ on $\mathcal H$, the radial coordinate $r(t)$ reaches $\eta$ at some finite time $T_M$, with $r(T_M)=\eta=MR_M(0)$. Integrating $\frac{\dd}{\dd t}\log r(t)=\frac{V^r}{r}(X_H(t))$, we obtain
\[
cT_M\le\int_0^{T_M}\frac{V^r}{r}(X_H(t))\dd t=\log M\le CT_M,
\]
which implies $T_M\sim\log M$. 
Since $X_H(t)\in\mathcal H$ for $0\le t\le T_M$, \eqref{3.14} yields
\begin{equation}\label{3.19}
	\int_0^{T_M}\lambda_{\max}(\sym\nabla_{r,\zeta}V)(X_H(t))\dd t\le\kappa_0\int_0^{T_M}\frac{V^r}{r}(X_H(t))\dd t=\kappa_0\log M.
\end{equation}

Fix $M$ and write the trajectory in the original coordinates as $\widetilde X_H(t)=X_H(t)+(0,t)=(r(t),\zeta(t)+t)$. By \eqref{3.18} and $r(t)\ge R_M(0)>0$, choose
\[
0<\ell_M<\frac14\min\left\{R_M(0),\inf_{0\le t\le T_M}(\rho(t)-1)\right\},
\]
and define
\[
\mathcal T_t:=\left\{x\in\R^3:\bigl(\sqrt{x_1^2+x_2^2}-r(t)\bigr)^2+\bigl(x_3-\zeta(t)-t\bigr)^2\le\ell_M^2\right\}.
\]
Then $\mathcal T_t$ is a compact solid torus separated from $\supp\Omega_H(t)$ and the symmetry axis for $0\le t\le T_M$.

Applying Lemma~\ref{lem3.2} with $T=T_M$, we obtain smooth solutions $U_n$ of the Euler equations satisfying \eqref{3.8}--\eqref{3.10}. Let $X_n(t)=(R_n(t),Z_n(t))$ satisfy $\frac{\mathrm d X_n}{\mathrm d t}(t)=(U_n^r,U_n^z)(t,X_n(t))$ with $X_n(0)=\widetilde X_H(0)$. We apply \eqref{3.8} and Gr\"onwall's inequality to get
\begin{equation}\label{3.20}
	\sup_{0\le t\le T_M}|X_n(t)-\widetilde X_H(t)|
	\le C_{T_M}\sup_{0\le t\le T_M}\|U_n(t)-U_H(t)\|_{L^\infty(\R^3)}
	\to0
	\qquad\text{as }n\to\infty.
\end{equation}

By \eqref{3.9} and \eqref{3.20}, we may choose $n$ sufficiently large so that, for all $0\le t\le T_M$,
\begin{equation}\label{3.21}
	|X_n(t)-\widetilde X_H(t)|<\frac{\ell_M}{2},\quad \sup_{x\in\supp\Omega_n(t)}\operatorname{dist}\bigl(x,\overline{B_1(t\mathbf e_z)}\bigr)<\frac{\ell_M}{2}.
\end{equation}
By \eqref{3.21}, the circle obtained by rotating $X_n(t)$ about the symmetry axis lies in $\mathcal T_t$ for $0\le t\le T_M$. 
Since $R_M(0)\le r(t)\le MR_M(0)$, $r(T_M)=MR_M(0)$, and $\ell_M<R_M(0)/4$, \eqref{3.21} implies
\[
\frac34R_M(0)\le R_n(t)\le MR_M(0)+\frac14R_M(0),\qquad 0\le t\le T_M,
\]
and
\[
\frac34MR_M(0)\le R_n(T_M)\le\frac54MR_M(0).
\]
Writing $\nabla\times U_n=w_n\mathbf e_\theta$, the support estimate in \eqref{3.21} and the choice of $\ell_M$ imply, for $0\le t\le T_M$,
\[
\operatorname{dist}(X_n(t),\supp w_n(t))\ge\rho(t)-1-\ell_M>3\ell_M>0.
\]

For symmetric $2\times2$ matrices $A=(a_{ij})$ and $B=(b_{ij})$, the variational characterization of the largest eigenvalue gives
\begin{equation}\label{3.22}
	|\lambda_{\max}(A)-\lambda_{\max}(B)|\le\sup_{|\xi|=1}|\xi^\top(A-B)\xi|\le2\max_{1\le i,j\le2}|a_{ij}-b_{ij}|.
\end{equation}
Since $U_H(t,r,z)=V(r,z-t)+\mathbf e_z$, we have $\nabla_{r,z}U_H(t,\widetilde X_H(t))=\nabla_{r,\zeta}V(X_H(t))$. By \eqref{3.22} and the smoothness of $U_H$ on $\mathcal T_t$, we have
\[
\begin{aligned}
	&\left|\lambda_{\max}(\sym\nabla_{r,z}U_n)(t,X_n(t))-\lambda_{\max}(\sym\nabla_{r,\zeta}V)(X_H(t))\right|\\
	&\qquad\le C\|\nabla_{r,z}(U_n-U_H)(t)\|_{L^\infty(\mathcal T_t)}+C_M|X_n(t)-\widetilde X_H(t)|.
\end{aligned}
\]

It follows from \eqref{3.10} and \eqref{3.20} that
$\lambda_{\max}(\sym\nabla_{r,z}U_n)(t,X_n(t))$ converges uniformly on $[0,T_M]$ to
$\lambda_{\max}(\sym\nabla_{r,\zeta}V)(X_H(t))$ as $n\to\infty$.
Since $V$ is smooth in $\mathcal H$ and $X_H([0,T_M])\subset\mathcal H$, \eqref{3.14} implies
\[
\min_{0\le t\le T_M}\lambda_{\max}(\sym\nabla_{r,\zeta}V)(X_H(t))>0.
\]
Hence, for sufficiently large $n$, we have $\lambda_{\max}(\sym\nabla_{r,z}U_n)(t,X_n(t))>0$ for all $0\le t\le T_M$ and
\begin{equation}\label{3.23}
	\int_0^{T_M}\left|\lambda_{\max}(\sym\nabla_{r,z}U_n)(t,X_n(t))-\lambda_{\max}(\sym\nabla_{r,\zeta}V)(X_H(t))\right|\dd t\le(\kappa-\kappa_0)\log M.
\end{equation}

Fix such an $n$, which may depend on $M$, and set $U_M=U_n$, $X_M=X_n$.
Using \eqref{3.19} and \eqref{3.23}, we obtain
\[
J_M\le\int_0^{T_M}\lambda_{\max}(\sym\nabla_{r,\zeta}V)(X_H(t))\,dt+(\kappa-\kappa_0)\log M\le\kappa\log M.
\]
This completes the proof of Proposition~\ref{prop3.1}.
\end{proof}

\subsection{Evolution of the vortex ring}

Fix $\kappa>1$ and $M\ge2$, and let $U_M$, $X_M$, and $T_M$ be given by Proposition~\ref{prop3.1}. Write $\nabla\times U_M=w_M\mathbf e_\theta$ and $q_M=w_M/r$.

Let $f\in C_c^\infty(D_1(0))$ be nonnegative with $\int_{\R^2}f=1$, and fix $0<\gamma<2$. By \eqref{3.6}, choose $a>0$ sufficiently small so that $D_a(X_M(0))$ is separated from the symmetry axis and $\supp w_M(0)$. Set $\Gamma=a^\gamma$ and define
\begin{equation}\label{ring-data}
	w_{s,a}(0,\tilde{x})=\Gamma a^{-2}f\left(\frac{\tilde{x}-X_M(0)}a\right),\quad
	q_{s,a}(0,\tilde{x})=\frac{w_{s,a}(0,\tilde{x})}{r}.
\end{equation}
Then $\supp w_{s,a}(0)\subset D_a(X_M(0))$ and
\[
\int_\Pi w_{s,a}(0,\tilde{x})\dd\tilde{x}=\Gamma.
\]
By Proposition~\ref{prop3.1}, $q_M(0)\in C_c^\infty(\R^3)$.
Since $\supp w_{s,a}(0)$ is separated from the symmetry axis, \eqref{ring-data} gives $q_{s,a}(0)\in C_c^\infty(\R^3)$.
Hence the initial relative vorticity
\[
q_a(0):=q_M(0)+q_{s,a}(0)\in C_c^\infty(\R^3).
\]
The corresponding initial velocity is
\begin{equation}\label{3.25}
	U_a(0)=U_M(0)+\BS[w_{s,a}(0)\mathbf e_\theta].
\end{equation}
Lemma~\ref{lem2.1} yields a unique global smooth axisymmetric solution $U_a(t)$ of \eqref{Euler} without swirl, with $q_a(t)\in C_c^\infty(\R^3)$ for all $t\ge0$.

To study the interaction between the background flow and the vortex ring, we decompose the relative vorticity into two components satisfying
\begin{equation}\label{3.26}
	\partial_t q_{j,a}+U_a\cdot\nabla q_{j,a}=0,
	\qquad j=b,s,
\end{equation}
with $q_{b,a}(0)=q_M(0)$ and $q_{s,a}(0)$ given by \eqref{ring-data}.
Uniqueness of the transport equation implies $q_a=q_{b,a}+q_{s,a}$.
Set
\[
w_{j,a}=rq_{j,a},\qquad
v_{j,a}=\BS[w_{j,a}\mathbf e_\theta],
\qquad j=b,s.
\]
By linearity of the Biot--Savart operator,
\begin{equation}\label{3.27}
	U_a(t)=v_{b,a}(t)+v_{s,a}(t).
\end{equation}

\begin{proposition}[Localization of the vortex ring]
	\label{prop3.3}
	Fix $\kappa>1$, $M\ge2$, $0<\gamma<2$, and $0<\beta<\gamma/2$. Let $U_M$, $X_M$, and $T_M$ be given by Proposition~\ref{prop3.1}, and let $U_a=v_{b,a}+v_{s,a}$ be the solution constructed in \eqref{ring-data}--\eqref{3.27}.
	There exist constants $a_M,C_M,c_M>0$ such that, for $0<a<a_M$ and $0\le t\le T_M$,
	\begin{equation}\label{3.28}
		\supp w_{s,a}(t)\subset D_{C_Ma^\beta}(X_M(t)),\qquad
		\left\|\frac{w_{s,a}(t)}{\Gamma}\right\|_{L^\infty}\le6\|f\|_\infty Ma^{-2}.
	\end{equation}
	Moreover,
	\begin{equation}\label{3.29}
		\|v_{b,a}(t)-U_M(t)\|_{C^2(\R^3)}\le C_M\Gamma,
	\end{equation}
	and
	\begin{equation}\label{3.30}
		\sup_{\tilde{x}\in\supp_{r,z}q_{b,a}(t)}
		\operatorname{dist}\bigl(\tilde{x},\supp_{r,z}q_M(t)\bigr)
		\le C_M\Gamma,
	\end{equation}
which, together with \eqref{3.6}, gives
	\begin{equation}\label{3.31}
		\operatorname{dist}\bigl(X_M(t),\supp_{r,z}q_{b,a}(t)\bigr)\ge c_M.
	\end{equation}
\end{proposition}

The proof of Proposition~\ref{prop3.3} proceeds in two steps. We first establish the stability of the background flow and then study the localization of the vortex ring.

Let $\Sigma(t)$ be the circle obtained by rotating $X_M(t)$ about the symmetry axis:
\begin{equation}\label{3.32}
	\Sigma(t):=\left\{(R_M(t)\cos\vartheta,R_M(t)\sin\vartheta,Z_M(t)):\vartheta\in[0,2\pi)\right\}.
\end{equation}
By axisymmetry and \eqref{3.6}, we may fix $h>0$, independent of $a$, such that
\begin{equation}\label{3.33}
	20h<\min\left\{\inf_{0\le t\le T_M}\operatorname{dist}\bigl(\supp_{\R^3}q_M(t),\Sigma(t)\bigr),\ \inf_{0\le t\le T_M}R_M(t)\right\}.
\end{equation}
For $A\subset\R^3$ and $\eta>0$, write
$N_\eta(A)=\{x\in\R^3:\operatorname{dist}(x,A)<\eta\}$.

\begin{lemma}\label{lem3.4}
	Under the assumptions of Proposition~\ref{prop3.3}, let $\Sigma(t)$ be defined by \eqref{3.32} and fix $h>0$ satisfying \eqref{3.33}. There exist constants $a_M,C_M>0$ such that, for every $0<a<a_M$ and $0<t_*\le T_M$ satisfying
	\begin{equation}\label{3.34}
		\sup_{0\le t\le t_*}\sup_{x\in\supp q_{s,a}(t)}
		\operatorname{dist}(x,\Sigma(t))\le h,
	\end{equation}
	we have
	\begin{equation}\label{3.35}
		\sup_{0\le t\le t_*}
		\left(
		\|q_{b,a}(t)-q_M(t)\|_{H^4(\R^3)}
		+\|v_{b,a}(t)-U_M(t)\|_{H^5(\R^3)}
		\right)\le C_M\Gamma,
	\end{equation}
	and
	\begin{equation}\label{3.36}
		\sup_{0\le t\le t_*}\sup_{x\in\supp q_{b,a}(t)}
		\operatorname{dist}(x,\supp q_M(t))\le C_M\Gamma,
	\end{equation}
where $C_M$ depends only on $M$, independently of $a$ and $t_*$.
\end{lemma}

\begin{proof}
	All Sobolev norms in this proof are taken over $\R^3$. Set
	\[
	Y(t):=\|q_{b,a}(t)-q_M(t)\|_{H^4}.
	\]
	Let $\tau_b\in(0,t_*]$ be the maximal time such that
	\begin{equation}\label{3.37}
		Y(t)<1,\qquad \supp q_{b,a}(t)\subset N_h(\supp q_M(t)),\qquad 0\le t<\tau_b.
	\end{equation}
	Since $q_{b,a}(0)=q_M(0)$, continuity gives $\tau_b>0$.
	
	By \eqref{3.26} and incompressibility, $w_{s,a}=rq_{s,a}$ satisfies
	\[
	\partial_t w_{s,a}+\partial_r(U_a^r w_{s,a})+\partial_z(U_a^z w_{s,a})=0.
	\]
	Since $w_{s,a}(0)\ge0$ and $\int_\Pi w_{s,a}(0,r,z)\dd r\dd z=\Gamma$, we have $w_{s,a}(t)\ge0$ and
	\[
	\int_\Pi w_{s,a}(t,r,z)\dd r\dd z=\Gamma.
	\]
	Moreover, \eqref{3.34} implies $r\le R_M(t)+h$ on $\supp w_{s,a}(t)$. Hence, for $0\le t\le t_*$,
	\[
		\|\Omega_{s,a}(t)\|_{L^1(\R^3)}
		=2\pi\int_\Pi r w_{s,a}(t,r,z)\dd r\dd z\le2\pi(R_M(t)+h)\Gamma\le C_M\Gamma.
	\]
	
	Choose a smooth axisymmetric cutoff $\chi\in C_c^\infty([0,T_M]\times\R^3)$, independent of $a$, such that, for $0\le t\le T_M$,
	\[
	\chi=1\quad\text{on }N_{2h}(\supp q_M(t)),\quad
	\chi=0\quad\text{on }N_{2h}(\Sigma(t)).
	\]
By \eqref{3.34} and the choice of $\chi$, we have $\operatorname{dist}(\supp\chi(t),\supp\Omega_{s,a}(t))\ge h$. Thus, for $0\le j\le5$ and $x\in\supp\chi(t)$, we have
	\[
		|\nabla^jv_{s,a}(t,x)|
		\le C_j\int_{\R^3}\frac{|\Omega_{s,a}(t,y)|}{|x-y|^{2+j}}\dd y
		\le C_jh^{-2-j}\|\Omega_{s,a}(t)\|_{L^1(\R^3)}
		\le C_{M,j,h}\Gamma.
	\]
The product estimate yields
\begin{equation}\label{3.38}
	\|\chi v_{s,a}(t)\|_{H^5}
	+\|\operatorname{div}(\chi v_{s,a})(t)\|_{H^4}
	\le C_M\sum_{j=0}^5\|\nabla^jv_{s,a}(t)\|_{L^\infty(\supp\chi(t))}
	\le C_M\Gamma.
\end{equation}
	
By \eqref{3.37} and the choice of $\chi$, we have $\chi\nabla q_{b,a}=\nabla q_{b,a}$ for $0\le t<\tau_b$. Thus the equation for $q_{b,a}$ can be written as
\[
\partial_tq_{b,a}+(v_{b,a}+\chi v_{s,a})\cdot\nabla q_{b,a}=0,
\]
while $q_M$ satisfies
\[
\partial_tq_M+U_M\cdot\nabla q_M=0.
\]
Then $q_{b,a}-q_M$ satisfies
\begin{equation}\label{3.39}
	\partial_t(q_{b,a}-q_M)+(v_{b,a}+\chi v_{s,a})\cdot\nabla(q_{b,a}-q_M)
	=-(v_{b,a}+\chi v_{s,a}-U_M)\cdot\nabla q_M.
\end{equation}

Writing $\Omega_{b,a}=\nabla\times v_{b,a}$ and $\Omega_M=\nabla\times U_M$, we have
\[
\Omega_{b,a}-\Omega_M=(q_{b,a}-q_M)(-x_2,x_1,0).
\]
Since $\supp q_{b,a}(t)$ and $\supp q_M(t)$ are contained in a fixed ball, it follows that
\[
\|\Omega_{b,a}-\Omega_M\|_{L^1}+\|\Omega_{b,a}-\Omega_M\|_{H^4}\le C_MY.
\]
The Hardy--Littlewood--Sobolev inequality and the $L^2$ boundedness of Riesz transforms yield
\begin{equation}\label{3.40}
		\|v_{b,a}-U_M\|_{H^5}
		\le C\left(\|\Omega_{b,a}-\Omega_M\|_{L^{6/5}}+\|\Omega_{b,a}-\Omega_M\|_{H^4}\right)\le C_MY.
\end{equation}
	
The $H^4$ energy estimate for \eqref{3.39} yields
\[
\begin{aligned}
	\frac12\frac{\dd}{\dd t}Y^2
	&\le C\|\operatorname{div}(\chi v_{s,a})\|_{L^\infty}Y^2\\
	&\quad+Y\sum_{|\alpha|\le4}\|[\partial^\alpha,(v_{b,a}+\chi v_{s,a})\cdot\nabla](q_{b,a}-q_M)\|_{L^2}\\
	&\quad+Y\|(v_{b,a}+\chi v_{s,a}-U_M)\cdot\nabla q_M\|_{H^4},
\end{aligned}
\]	
where $[A,B]=AB-BA$. Here we used $\operatorname{div}v_{b,a}=0$. The commutator estimate gives
\[
\sum_{|\alpha|\le4}\|[\partial^\alpha,(v_{b,a}+\chi v_{s,a})\cdot\nabla](q_{b,a}-q_M)\|_{L^2}
\le C\|v_{b,a}+\chi v_{s,a}\|_{H^5}Y.
\]
Since $\sup_{0\le t\le T_M}\|q_M(t)\|_{H^5}<\infty$, the product estimate yields
\[
\|(v_{b,a}+\chi v_{s,a}-U_M)\cdot\nabla q_M\|_{H^4}
\le C_M\|v_{b,a}+\chi v_{s,a}-U_M\|_{H^4}.
\]
Consequently,
\[
\begin{aligned}
	\frac12\frac{\dd}{\dd t}Y^2
	&\le C\left(\|v_{b,a}+\chi v_{s,a}\|_{H^5}+\|\operatorname{div}(\chi v_{s,a})\|_{L^\infty}\right)Y^2\\
	&\quad+C_M\|v_{b,a}+\chi v_{s,a}-U_M\|_{H^4}Y.
\end{aligned}
\]
Using \eqref{3.40}, \eqref{3.38}, and $Y<1$, we obtain
\[
\frac12\frac{\dd}{\dd t}Y^2\le C_MY^2+C_M\Gamma Y,\qquad Y(0)=0.
\]
Applying Gr\"onwall's inequality to $(Y^2+\varepsilon^2)^{1/2}$ and letting $\varepsilon\to0$, we have, for $0\le t<\tau_b$,
\begin{equation}\label{3.41}
	Y(t)\le C_M\Gamma\int_0^t e^{C_M(t-s)}\dd s\le C_M\Gamma.
\end{equation}
This estimate and \eqref{3.40} establish \eqref{3.35} for $0\le t<\tau_b$. Sobolev embedding further yields
\begin{equation}\label{3.42}
	\|v_{b,a}(t)-U_M(t)\|_{C^2(\R^3)}
	\le C\|v_{b,a}(t)-U_M(t)\|_{H^5}
	\le C_M\Gamma.
\end{equation}

Let $\Phi_a$ and $\Phi_M$ be the flow maps generated by $U_a$ and $U_M$, respectively. The transport equations for $q_{b,a}$ and $q_M$ imply
\[
\supp q_{b,a}(t)=\Phi_a(t,\supp q_M(0)),\qquad
\supp q_M(t)=\Phi_M(t,\supp q_M(0)).
\]
Fix $x_0\in\supp q_M(0)$. By \eqref{3.37}, $\Phi_a(t,x_0)\in N_h(\supp q_M(t))$ for $0\le t<\tau_b$. The difference of the flow maps satisfies
\[
\begin{aligned}
	\frac{\dd}{\dd t}\bigl(\Phi_a(t,x_0)-\Phi_M(t,x_0)\bigr)
	&=(v_{b,a}-U_M)(t,\Phi_a(t,x_0))+v_{s,a}(t,\Phi_a(t,x_0))\\
	&\quad+U_M(t,\Phi_a(t,x_0))-U_M(t,\Phi_M(t,x_0)).
\end{aligned}
\]
Since $\chi=1$ on $N_h(\supp q_M(t))$, \eqref{3.38} and Sobolev embedding give $|v_{s,a}(t,\Phi_a(t,x_0))|\le C_M\Gamma$. By \eqref{3.42} and the Lipschitz continuity of $U_M$, we obtain
\[
|\Phi_a(t,x_0)-\Phi_M(t,x_0)|
\le C_M\Gamma t+C_M\int_0^t|\Phi_a(s,x_0)-\Phi_M(s,x_0)|\dd s.
\]
Gr\"onwall's inequality gives $|\Phi_a(t,x_0)-\Phi_M(t,x_0)|\le C_M\Gamma$ for $x_0\in\supp q_M(0)$ and $0\le t<\tau_b$. Hence
\begin{equation}\label{3.43}
	\sup_{x\in\supp q_{b,a}(t)}\operatorname{dist}(x,\supp q_M(t))
	\le\sup_{x_0\in\supp q_M(0)}|\Phi_a(t,x_0)-\Phi_M(t,x_0)|
	\le C_M\Gamma.
\end{equation}

Choose $a>0$ sufficiently small so that $C_M\Gamma=C_Ma^\gamma<\min\{1/2,h/2\}$. Equations \eqref{3.41} and \eqref{3.43} imply, for $0\le t<\tau_b$,
\begin{equation}\label{3.44}
	Y(t)<\frac12,\qquad \supp q_{b,a}(t)\subset N_{h/2}(\supp q_M(t)),\qquad 0\le t<\tau_b.
\end{equation}
Since \eqref{3.44} strictly improves \eqref{3.37}, continuity and the maximality of $\tau_b$ imply $\tau_b=t_*$. Consequently, \eqref{3.35} and \eqref{3.36} hold on $[0,t_*]$.
\end{proof}

Lemma~\ref{lem3.4} shows that the vortex ring perturbs
the background flow only slightly as long as its vorticity remains
supported within distance $h$ of the reference circle $\Sigma(t)$.
We next derive the localization estimate needed to verify this condition.

\begin{lemma}\label{lem3.5}
	Under the assumptions of Proposition~\ref{prop3.3}, fix $0<t_*\le T_M$ and let $X_a:[0,t_*]\to\Pi$ solve
\begin{align}\label{3.45}
		\frac{\dd X_a}{\dd t}
	=(v_{b,a}^r,v_{b,a}^z)(t,X_a(t)),
	\qquad X_a(0)=X_M(0).
\end{align}
	Suppose that $X_a(t)$ remains in a fixed compact subset $K\subset\Pi$ and that, for some $\rho_0,L>0$, independent of $a$ and $t_*$,
	\[
	\sup_{0\le t\le t_*}
	\|\nabla_{r,z}v_{b,a}(t)\|_{L^\infty(D_{\rho_0}(X_a(t)))}\le L,
	\]
	where $\rho_0$ is sufficiently small that $D_{\rho_0}(X)\subset\Pi$ for all $X\in K$.
There exist constants \(a_M,C_M>0\), depending only on \(K\), \(\rho_0\), \(L\), \(T_M\), \(f\), \(R_M(0)\), \(\gamma\), and \(\beta\), and independent of \(t_*\), such that, for \(0<a<a_M\),
\begin{equation}\label{3.46}
	\supp w_{s,a}(t)\subset D_{C_Ma^\beta}(X_a(t)),
	\qquad 0\le t\le t_*.
\end{equation}
\end{lemma}

\begin{proof}
	Fix \(0<d_0<\rho_0\) and choose \(a<d_0\) small. Let \(\tau\) be the first exit time of \(\supp w_{s,a}(t)\) from \(D_{d_0}(X_a(t))\), with \(\tau=t_*\) if the support stays inside the disk throughout \([0,t_*]\).
	
	For \(0\le t\le\tau\), \(\supp w_{s,a}(t)\) lies in the closed \(d_0\)-neighborhood of \(K\), which is compactly contained in \(\Pi\); in particular, \(r\) is bounded above and below by positive constants on this support. Since \(q_{s,a}\) is transported by the flow, incompressibility gives
	\begin{equation}\label{3.47}
		\partial_t w_{s,a}
		+\operatorname{div}_{r,z}(U_aw_{s,a})=0.
	\end{equation}
	By \eqref{ring-data}, \(\|q_{s,a}(0)\|_\infty\le C\Gamma a^{-2}\) for \(a<R_M(0)/2\). Conservation of circulation and the transport of \(q_{s,a}\) then yield
	\[
	\int_\Pi w_{s,a}\dd\tilde{x}=\Gamma,
	\qquad
	0\le w_{s,a}=rq_{s,a}
	\le C\|q_{s,a}(0)\|_\infty
	\le C\Gamma a^{-2}.
	\]
Extend \(w_{s,a}\) by zero to \(\R^2\) and write
	\[
	v_{s,a}(t,\tilde{x})
	=(K_2*w_{s,a})(t,\tilde{x})
	+\int_\Pi
	\bigl[K_{\rm axi}(\tilde{x},\tilde{y})-K_2(\tilde{x}-\tilde{y})\bigr]
	w_{s,a}(t,\tilde{y})\dd\tilde{y}.
	\]
	For $\tilde{x}\in D_{d_0}(X_a(t))$ and
	$\tilde{y}\in\supp w_{s,a}(t)$, both points lie in a fixed compact subset of $\Pi$.
	Hence \eqref{2.9} and smoothness away from the diagonal give
	\[
	|K_{\rm axi}(\tilde{x},\tilde{y})-K_2(\tilde{x}-\tilde{y})|
	\le C\left(1+\log_+\frac1{|\tilde{x}-\tilde{y}|}\right).
	\]
	Splitting the integral at $|\tilde{x}-\tilde{y}|=a$, we use the
	$L^\infty$ bound in the near region and conservation of circulation
	in the far region to obtain
	\begin{equation}\label{3.48}
		\begin{aligned}
			\|v_{s,a}(t)-K_2*w_{s,a}(t)\|_{L^\infty(D_{d_0}(X_a(t)))}
			&\le C\Gamma a^{-2}\int_0^a(1+|\log s|)s\dd s
			+C\Gamma(1+|\log a|)\\
			&\le C\Gamma(1+|\log a|)=:\delta_a.
		\end{aligned}
	\end{equation}
	
Since \(\beta<\gamma/2\), we fix an even integer \(k>2\) large enough that
\[
\gamma-1+\frac{k}{2}(\gamma/2-\beta)>\beta.
\]
Define
\[
I_k(t):=\frac1\Gamma\int_\Pi|\tilde{x}-X_a(t)|^k
w_{s,a}(t,\tilde{x})\dd\tilde{x},
\qquad
F_k(\xi):=|\xi|^{k-2}\xi.
\]
Write \(\xi=\tilde{x}-X_a(t)\) and \(\eta=\tilde{y}-X_a(t)\).
Differentiating \(I_k\) in time and using \eqref{3.47} and \eqref{3.45}, integration by parts gives
\begin{equation}\label{3.49}
	\begin{aligned}
		\frac{\mathrm dI_k}{\mathrm dt}
		&=\frac{k}{\Gamma}\int_\Pi F_k(\xi)\cdot
		\bigl(v_{b,a}(t,\tilde{x})-v_{b,a}(t,X_a)\bigr)
		w_{s,a}\dd\tilde{x}\\
		&\quad+\frac{k}{\Gamma}\int_\Pi F_k(\xi)\cdot
		(K_2*w_{s,a})(\tilde{x})w_{s,a}\dd\tilde{x}\\
		&\quad+\frac{k}{\Gamma}\int_\Pi F_k(\xi)\cdot
		(v_{s,a}-K_2*w_{s,a})(\tilde{x})w_{s,a}\dd\tilde{x}.
	\end{aligned}
\end{equation}
For the first term on the right-hand side, the Lipschitz bound for \(v_{b,a}\) gives
\[
\left|
\frac{k}{\Gamma}\int_\Pi F_k(\xi)\cdot
\bigl(v_{b,a}(t,\tilde{x})-v_{b,a}(t,X_a)\bigr)
w_{s,a}\dd\tilde{x}
\right|
\le
\frac{kL}{\Gamma}\int_\Pi |F_k(\xi)|\,|\xi|\,w_{s,a}\dd\tilde{x}
=
\frac{kL}{\Gamma}\int_\Pi |\xi|^k w_{s,a}\dd\tilde{x}
=
kLI_k,
\]
where we used \(|F_k(\xi)|=|\xi|^{k-1}\).
	
	For the planar term, exchanging $\tilde{x}$ and $\tilde{y}$
	and using the oddness of $K_2$ yield
	\begin{equation}\label{3.50}
		\begin{aligned}
			&\frac{k}{\Gamma}\int_\Pi F_k(\xi)\cdot
			(K_2*w_{s,a})(\tilde{x})w_{s,a}(\tilde{x})\dd\tilde{x}\\
			&\qquad=\frac{k}{2\Gamma}\iint_{\Pi\times\Pi}
			\bigl(F_k(\xi)-F_k(\eta)\bigr)\cdot K_2(\xi-\eta)
			w_{s,a}(\tilde{x})w_{s,a}(\tilde{y})
			\dd\tilde{x}\dd\tilde{y}.
		\end{aligned}
	\end{equation}
	The mean value theorem gives
	\[
	|F_k(\xi)-F_k(\eta)|\,|K_2(\xi-\eta)|
	\le C_k\bigl(|\xi|^{k-2}+|\eta|^{k-2}\bigr).
	\]
	Using $\int_\Pi w_{s,a}\dd\tilde{x}=\Gamma$
	and H\"older's inequality in \eqref{3.50}, we obtain
	\begin{equation}\label{3.51}
		\begin{aligned}
			&\left|\frac{k}{\Gamma}\int_\Pi F_k(\xi)\cdot
			(K_2*w_{s,a})(\tilde{x})w_{s,a}(\tilde{x})\dd\tilde{x}\right|\\
			&\qquad\le C_k\int_\Pi|\xi|^{k-2}
			w_{s,a}(\tilde{x})\dd\tilde{x}
			\le C_k\Gamma I_k^{1-2/k}.
		\end{aligned}
	\end{equation}
	The bound for $v_{s,a}-K_2*w_{s,a}$ in
	\eqref{3.48} and H\"older's inequality yield
	\begin{equation}\label{3.52}
		\begin{aligned}
			&\left|\frac{k}{\Gamma}\int_\Pi F_k(\xi)\cdot
			(v_{s,a}-K_2*w_{s,a})(\tilde{x})
			w_{s,a}\dd\tilde{x}\right|\\
			&\qquad\le\frac{k\delta_a}{\Gamma}
			\int_\Pi|\xi|^{k-1}w_{s,a}\dd\tilde{x}
			\le k\delta_a I_k^{1-1/k}.
		\end{aligned}
	\end{equation}
	Combining these bounds gives
	\begin{equation}\label{3.53}
		\frac{\mathrm dI_k}{\mathrm dt}
		\le kLI_k+C_k\Gamma I_k^{1-2/k}
		+k\delta_a I_k^{1-1/k}.
	\end{equation}
	For sufficiently small $a$, \eqref{3.48}
	and $\Gamma=a^\gamma$ give $\delta_a\le C\Gamma^{1/2}$.
	By Young's inequality,
	\[
	\begin{aligned}
		\Gamma I_k^{1-2/k}
		&\le C_k(I_k+\Gamma^{k/2}),\\
		\delta_a I_k^{1-1/k}
		&\le C_k(I_k+\delta_a^k)
		\le C_k(I_k+\Gamma^{k/2}).
	\end{aligned}
	\]
	Consequently, \eqref{3.53} gives
	\[
	\frac{\mathrm dI_k}{\mathrm dt}
	\le C_{k,L}(I_k+\Gamma^{k/2}),
	\]
	which, together with $I_k(0)\le a^k\le\Gamma^{k/2}$ and Gr\"onwall's inequality, yields
	\begin{equation}\label{3.54}
		I_k(t)\le C_{k,M}\Gamma^{k/2},
		\qquad 0\le t\le\tau.
	\end{equation}
	
	For any $\tilde{x}_0\in\supp w_{s,a}(0)$, let $\tilde{x}(t)$ solve
	\[
	\frac{\mathrm d\tilde{x}}{\mathrm dt}
	=(U_a^r,U_a^z)(t,\tilde{x}(t)),
	\qquad
	\tilde{x}(0)=\tilde{x}_0.
	\]
	Since the support of $w_{s,a}$ is transported by $U_a$,
	these trajectories cover $\supp w_{s,a}(t)$.
	Set
	\[
	\rho(t):=|\tilde{x}(t)-X_a(t)|.
	\]
	
We next estimate \(K_2*w_{s,a}\) along the particle trajectory for \(\rho\ge a^\beta\). Split the convolution into the part over \(D_{\rho/2}(X_a)\) and the part over \(\Pi\setminus D_{\rho/2}(X_a)\). For \(\tilde{y}\in D_{\rho/2}(X_a)\), we have \(|\tilde{x}-\tilde{y}|\ge\rho/2\), so conservation of circulation gives
\[
\left|\int_{D_{\rho/2}(X_a)}
K_2(\tilde{x}-\tilde{y})w_{s,a}(\tilde{y})\dd\tilde{y}\right|
\le\frac{C\Gamma}{\rho}.
\]
For the second part, let
\[
g(\tilde{y}):=
w_{s,a}(\tilde{y})
\mathbf1_{\Pi\setminus D_{\rho/2}(X_a)}(\tilde{y}).
\]
	The definition of $I_k$ and the $L^\infty$ bound for $w_{s,a}$ give
	\[
	\|g\|_{L^1(\R^2)}
	\le\Gamma\left(\frac2\rho\right)^k I_k,
	\qquad
	\|g\|_{L^\infty(\R^2)}
	\le C\Gamma a^{-2}.
	\]
	For any $s>0$, splitting the convolution at
	$|\tilde{x}-\tilde{y}|=s$ and using
	$|K_2(h)|\le C|h|^{-1}$, we have
	\[
	\begin{aligned}
		|(K_2*g)(\tilde{x})|
		&\le C\|g\|_{L^\infty}
		\int_{|h|<s}\frac1{|h|}\dd h
		+\frac C{s}\|g\|_{L^1}\\
		&\le C\left(s\|g\|_{L^\infty}
		+s^{-1}\|g\|_{L^1}\right).
	\end{aligned}
	\]
	Taking $s=(\|g\|_{L^1}/\|g\|_{L^\infty})^{1/2}$
	when $g\ne0$, and applying \eqref{3.54}, we obtain
	\[
	\begin{aligned}
		|(K_2*g)(\tilde{x})|
		\le C\|g\|_{L^1}^{1/2}\|g\|_{L^\infty}^{1/2}
		&\le C_{k,M}\Gamma a^{-1}
		\left(\frac{\sqrt\Gamma}{\rho}\right)^{k/2}\\
		&\le C_{k,M}a^{\gamma-1+\frac k2(\gamma/2-\beta)}
		\le a^\beta
	\end{aligned}
	\]
	for sufficiently small $a$, by the choice of $k$.
	The bound is immediate if $g=0$.
	Combining the estimates over $D_{\rho/2}(X_a)$
	and $\Pi\setminus D_{\rho/2}(X_a)$ gives
	\begin{equation}\label{3.55}
		|(K_2*w_{s,a})(t,\tilde{x})|
		\le\frac{C\Gamma}{\rho}+a^\beta,
		\qquad \rho\ge a^\beta.
	\end{equation}
	
	Since $\tilde{x}(t)$ and $X_a(t)$ are trajectories of
	$U_a$ and $v_{b,a}$, respectively, subtracting their equations gives
	\[
	\frac{\mathrm d}{\mathrm dt}(\tilde{x}-X_a)
	=v_{b,a}(t,\tilde{x})-v_{b,a}(t,X_a)
	+v_{s,a}(t,\tilde{x}).
	\]
	The Lipschitz bound for $v_{b,a}$,
	\eqref{3.48}, and
	\eqref{3.55} yield
	\[
	\frac{\mathrm d\rho}{\mathrm dt}
	\le L\rho+\frac{C\Gamma}{\rho}+a^\beta+\delta_a,
	\qquad \rho\ge a^\beta.
	\]
	Since $\beta<\gamma/2$ and $\Gamma=a^\gamma$,
	for sufficiently small $a$,
	\[
	\frac{\Gamma}{\rho}\le a^{\gamma-2\beta}\rho,
	\qquad
	\delta_a\le Ca^\beta\le C\rho.
	\]
	Therefore,
	\begin{equation}\label{3.56}
		\frac{\mathrm d\rho}{\mathrm dt}\le C\rho
		\qquad\text{whenever }\rho\ge a^\beta.
	\end{equation}
To cover the case $\rho(t)<a^\beta$, set
	\[
	\widehat\rho(t):=\max\{\rho(t),a^\beta\}.
	\]
	Since both trajectories are smooth, $\widehat\rho$
	is absolutely continuous and, by
	\eqref{3.56}, satisfies
	\[
	\frac{\mathrm d\widehat\rho}{\mathrm dt}
	\le C\widehat\rho
	\]
	for almost every $t\in[0,\tau]$.
	Since $\rho(0)\le a<a^\beta$,
	Gr\"onwall's inequality yields
	\[
	\rho(t)\le\widehat\rho(t)
	\le a^\beta e^{Ct}
	\le a^\beta e^{CT_M}.
	\]
	Since this bound is uniform over
	$\tilde{x}_0\in\supp w_{s,a}(0)$, we obtain
	\begin{equation}\label{3.57}
		\supp w_{s,a}(t)
		\subset\overline{D_{a^\beta e^{CT_M}}(X_a(t))},
		\qquad 0\le t\le\tau.
	\end{equation}
Choose \(a>0\) small enough that
\(a^\beta e^{CT_M}<d_0/2\). Then
\[
\supp w_{s,a}(t)\subset D_{d_0/2}(X_a(t)),
\qquad 0\le t\le\tau.
\]
The definition of \(\tau\) then gives \(\tau=t_*\). Thus \eqref{3.46} holds with
\(C_M=2e^{CT_M}\).
\end{proof}

We now close the bootstrap. We compare the trajectories $X_a$ and $X_M$ using the estimate for $v_{b,a}-U_M$ in Lemma~\ref{lem3.4}. By Lemma~\ref{lem3.5}, the support of $w_{s,a}(t)$ stays within distance $C_Ma^\beta$ of $X_a(t)$.

\begin{proof}[Proof of Proposition~\ref{prop3.3}]
Let $\Sigma(t)$ be the circle defined above and fix $h$ as in \eqref{3.33}. For $0\le t\le T_M$, set
\[
d_s(t):=\max_{x\in\supp q_{s,a}(t)}\operatorname{dist}(x,\Sigma(t)).
\]
The continuity of $d_s$ follows from the smoothness of the flow map and the continuity of $\Sigma(t)$.
Take $0<a<\min\{h,1\}$. By \eqref{ring-data}, $d_s(0)\le a<h$. Let $\tau$ be the first time at which $d_s(\tau)=h$, with $\tau=T_M$ if no such time exists. Then $d_s(t)\le h$ on $[0,\tau]$.

Applying Lemma~\ref{lem3.4} with $t_*=\tau$, we deduce from \eqref{3.35}, \eqref{3.36} and the Sobolev embedding $H^5(\R^3)\hookrightarrow C^2(\R^3)$ that, for $0\le t\le\tau$,
\[
\begin{aligned}
	\|v_{b,a}(t)-U_M(t)\|_{C^2(\R^3)}&\le C_M\Gamma,\\
	\sup_{x\in\supp q_{b,a}(t)}\operatorname{dist}(x,\supp q_M(t))&\le C_M\Gamma,
\end{aligned}
\]
where $C_M$ is independent of $a$ and $\tau$.

Let $X_a$ solve \eqref{3.45}. Since $X_a(0)=X_M(0)$, the estimate for $v_{b,a}-U_M$ and the Lipschitz continuity of $U_M$ give
\[
|X_a(t)-X_M(t)|\le C_M\Gamma t+C_M\int_0^t|X_a(s)-X_M(s)|\dd s.
\]
By Gr\"onwall's inequality,
\begin{equation}\label{3.58}
	\sup_{0\le t\le\tau}|X_a(t)-X_M(t)|\le C_M\Gamma.
\end{equation}

For sufficiently small $a$, we have $C_M\Gamma<h$. Thus $X_a([0,\tau])$ lies in the closed $h$-neighborhood of $X_M([0,T_M])$, which is compactly contained in $\Pi$.
Since $R_M(t)>20h$, we also have $D_h(X_a(t))\subset\Pi$.
Using the $C^2$ estimate for $v_{b,a}-U_M$ again, we obtain
\[
\sup_{0\le t\le\tau}\|\nabla_{r,z}v_{b,a}(t)\|_{L^\infty(D_h(X_a(t)))}\le C_M.
\]

For $x=(r\cos\vartheta,r\sin\vartheta,z)$, we have
\[
\operatorname{dist}(x,\Sigma(t))=|(r,z)-X_M(t)|.
\]
Since $d_s(t)\le h$ and $R_M(t)>20h$ on $[0,\tau]$, $\supp_{r,z}q_{s,a}(t)$ remains in a compact subset of $\Pi$ and coincides with $\supp w_{s,a}(t)$.
Applying Lemma~\ref{lem3.5} with $\rho_0=h$, we obtain
\[
\supp w_{s,a}(t)\subset D_{C_Ma^\beta}(X_a(t)),\qquad 0\le t\le\tau.
\]
By \eqref{3.58} and $\Gamma=a^\gamma\le a^\beta$, after enlarging $C_M$ we have
\[
\supp w_{s,a}(t)\subset D_{C_Ma^\beta}(X_M(t)),\qquad 0\le t\le\tau.
\]
Hence
\begin{equation}\label{3.59}
	d_s(t)\le C_Ma^\beta,\qquad 0\le t\le\tau.
\end{equation}
The smallness conditions on $a$ in both lemmas are independent of $\tau$. We may therefore choose $a$ so that both lemmas apply and $C_Ma^\beta<h/2$.
If $\tau<T_M$, then $d_s(\tau)=h$, contradicting \eqref{3.59}.
Thus $\tau=T_M$, and the support inclusion in \eqref{3.28} and \eqref{3.29} hold on $[0,T_M]$.

Since the map $x\mapsto\tilde{x}$ is $1$-Lipschitz, \eqref{3.36} implies \eqref{3.30}.
It follows from \eqref{3.33} that
\[
\operatorname{dist}\bigl(X_M(t),\supp_{r,z}q_{b,a}(t)\bigr)
\ge \operatorname{dist}\bigl(\Sigma(t),\supp_{\R^3} q_M(t)\bigr)-C_M\Gamma
\ge 19h.
\] This proves \eqref{3.31}.
	
	It remains to bound the vorticity of the ring. Transport of $q_{s,a}$ and \eqref{ring-data} give
	\[
	\|q_{s,a}(t)\|_\infty=\|q_{s,a}(0)\|_\infty
	\le\frac{\Gamma\|f\|_\infty}{(R_M(0)-a)a^2}.
	\]
	On $\supp w_{s,a}(t)$, estimates \eqref{3.59} and \eqref{3.5} give $r\le R_M(t)+C_Ma^\beta\le 2MR_M(0)+C_Ma^\beta$. For fixed $M$, take $a<R_M(0)/2$ small enough that $C_Ma^\beta\le MR_M(0)$. Since $w_{s,a}=r q_{s,a}$, it follows that
	\[
	\left\|\frac{w_{s,a}(t)}{\Gamma}\right\|_\infty
	\le\frac{3MR_M(0)}{R_M(0)-a}\frac{\|f\|_\infty}{a^2}
	\le 6\|f\|_\infty M a^{-2}.
	\]
	This completes the proof of \eqref{3.28}.
\end{proof}

\subsection{A logarithmic energy estimate}
\label{energy}

Estimate \eqref{3.28} localizes the vorticity of the ring at the scale $a^\beta$, which is too coarse to obtain the required $L^p$ growth from Lemma~\ref{Stokes}.
We therefore introduce a modified energy whose evolution depends only on the background velocity.

Fix $M\ge2$. As in \eqref{ring-data}--\eqref{3.27}, let $w_{s,a}$ denote the azimuthal vorticity of the ring, $v_{s,a}$ its induced velocity, and $v_{b,a}$ the velocity induced by the background vorticity.
By \eqref{3.26} and \eqref{3.27}, $w_{s,a}$ satisfies
\begin{equation}\label{3.60}
	\partial_tw_{s,a}
	+\operatorname{div}_{r,z}
	\bigl((v_{b,a}+v_{s,a})w_{s,a}\bigr)=0,
	\quad
	v_{s,a}=\frac1r
	(-\partial_z\psi_{s,a},\partial_r\psi_{s,a}),
\end{equation}
where the streamfunction is given by
\[
\psi_{s,a}(t,\tilde{x})=\int_\Pi G(\tilde{x},\tilde{y})w_{s,a}(t,\tilde{y})\dd\tilde{y},
\]
with $G$ defined by the angular integral in \eqref{2.5}.
The background velocity also satisfies
\[
\partial_r(rv_{b,a}^r)+\partial_z(rv_{b,a}^z)=0.
\]

By \eqref{ring-data} and conservation of circulation, we have
\begin{equation}\label{circulation}
	\int_\Pi w_{s,a}(t,\tilde{x})\dd\tilde{x}=\Gamma=a^\gamma.
\end{equation}
Extending $w_{s,a}(t)$ by zero to $\R^2$, we define its normalized logarithmic energy, as in Lemma~\ref{log-bound}, by
\[
\mathcal L(w_{s,a}(t))
=\frac1{\Gamma^2}\iint_{\Pi\times\Pi}
\log\frac1{|\tilde{x}-\tilde{y}|}
w_{s,a}(t,\tilde{x})w_{s,a}(t,\tilde{y})
\dd\tilde{x}\dd\tilde{y}.
\]

\begin{proposition}[Logarithmic energy and background strain]
	\label{prop3.6}
	Let $w_{s,a}$ and $v_{b,a}$ be defined in \eqref{ring-data}--\eqref{3.27}, and let $X_a$ be the background trajectory introduced in Lemma~\ref{lem3.5}.
	Fix a compact set $K\subset\Pi$ and a bounded open set $K_1$ such that $K\subset K_1\subset\Pi$.
	
	Suppose that there exist $d_a>0$ satisfying $d_a\log(1/a)\to0$ as $a\to0$ and $D>0$ independent of $a$, such that, for $0\le t\le T_M$,
	\begin{equation}\label{3.62}
		\supp w_{s,a}(t)\subset D_{d_a}(X_a(t))\subset K,
		\qquad
		\|w_{s,a}(t)\|_{L^\infty(\Pi)}\le D\Gamma a^{-2}.
	\end{equation}
	In addition, we assume that, as $a\to0$,
	\begin{equation}\label{3.63}
		v_{b,a}\to U_M
		\quad\text{in }C([0,T_M];C^1(K_1)),
		\quad
		X_a\to X_M
		\quad\text{uniformly on }[0,T_M].
	\end{equation}
	Then, with $J_M$ defined in \eqref{3.7},
	\begin{equation}\label{log-energy}
		\mathcal L(w_{s,a}(T_M))
		\ge\mathcal L(w_{s,a}(0))-J_M-o_M(1),
	\end{equation}
	where $o_M(1)\to0$ as $a\to0$ for each fixed $M$.
\end{proposition}

We first establish evolution identities for the energy and radial moment of the vortex ring. The contributions of $v_{s,a}$ vanish in both identities.

\begin{lemma}[Energy and radial moment identities]
	\label{lem3.7}
	For the ring vorticity $w_{s,a}$ in \eqref{3.60}--\eqref{circulation}, set
	\[
	E_a(t):=\iint_{\Pi\times\Pi}
	G(\tilde{x},\tilde{y})w_{s,a}(t,\tilde{x})w_{s,a}(t,\tilde{y})\dd\tilde{x}\dd\tilde{y},
	\quad
	R_a(t):=\left(\frac1\Gamma\int_\Pi r^2w_{s,a}(t,\tilde{x})\dd\tilde{x}\right)^{1/2}.
	\]
	Then, for $0\le t\le T_M$,
	\begin{equation}\label{3.65}
		\frac{\mathrm d E_a}{\mathrm d t}
		=\iint_{\Pi\times\Pi}
		\bigl[v_{b,a}(t,\tilde{x})\cdot\nabla_{\tilde{x}}
		+v_{b,a}(t,\tilde{y})\cdot\nabla_{\tilde{y}}\bigr]
		G(\tilde{x},\tilde{y})w_{s,a}(t,\tilde{x})w_{s,a}(t,\tilde{y})\dd\tilde{x}\dd\tilde{y},
	\end{equation}
	and
	\begin{equation}\label{3.66}
		\frac1{R_a}\frac{\mathrm d R_a}{\mathrm d t}
		=\frac1{\Gamma R_a^2}\int_\Pi
		rv_{b,a}^r(t,\tilde{x})w_{s,a}(t,\tilde{x})\dd\tilde{x}.
	\end{equation}
\end{lemma}

\begin{proof}
	By \eqref{circulation}, the circulation of the vortex ring is conserved.
	Using the streamfunction equation
	$-\operatorname{div}_{r,z}(r^{-1}\nabla_{r,z}\psi_{s,a})=w_{s,a}$
	and integration by parts, we obtain
	\[
	\frac12\int_{\R^3}|v_{s,a}(t)|^2\dd x
	=\pi\int_\Pi\frac{|\nabla_{r,z}\psi_{s,a}|^2}{r}\dd\tilde{x}
	=\pi E_a(t).
	\]
	
	Differentiating $E_a$ in time and using the symmetry of $G$ and \eqref{3.60}, we have
	\[
	\begin{aligned}
		\frac{\mathrm d E_a}{\mathrm d t}
		=2\int_\Pi\psi_{s,a}\partial_tw_{s,a}\dd \tilde{x}&=2\int_\Pi\nabla_{r,z}\psi_{s,a}
		\cdot(v_{s,a}+v_{b,a})w_{s,a}\dd \tilde{x}\\
		&=2\int_\Pi\nabla_{r,z}\psi_{s,a}
		\cdot v_{b,a}w_{s,a}\dd \tilde{x},
	\end{aligned}
	\]
	where the last equality follows from $\nabla_{r,z}\psi_{s,a}\cdot v_{s,a}=0$.
	Using $\psi_{s,a}=Gw_{s,a}$, we obtain
	\[
	\frac{\mathrm d E_a}{\mathrm d t}
	=2\iint_{\Pi\times\Pi}
	v_{b,a}(t,\tilde{x})\cdot\nabla_{\tilde{x}}G(\tilde{x},\tilde{y})
	w_{s,a}(t,\tilde{x})w_{s,a}(t,\tilde{y})
	\dd\tilde{x}\dd\tilde{y}.
	\]
	Exchanging $\tilde{x}$ and $\tilde{y}$ and using the symmetry of $G$, we conclude that \eqref{3.65} holds.

	For the radial moment, \eqref{3.60} and integration by parts yield
	\[
	\begin{aligned}
		\frac{\dd}{\dd t}(\Gamma R_a^2)
		&=2\int_\Pi r(v_{s,a}^r+v_{b,a}^r)w_{s,a}\dd\tilde{x}\\
		&=-2\int_\Pi\partial_z\psi_{s,a}w_{s,a}\dd\tilde{x}
		+2\int_\Pi rv_{b,a}^r w_{s,a}\dd\tilde{x}.
	\end{aligned}
	\]
	By \eqref{2.5}, $G$ depends on $z,z'$ only through $z-z'$, so $(\partial_z+\partial_{z'})G=0$ off the diagonal. Exchanging $\tilde{x}$ and $\tilde{y}$ and using the symmetry of $G$, we obtain
	\[
	\begin{aligned}
		\int_\Pi\partial_z\psi_{s,a}(t,\tilde{x})
		w_{s,a}(t,\tilde{x})\dd\tilde{x}
		&=\frac12\iint_{\Pi\times\Pi}
		(\partial_z+\partial_{z'})G(\tilde{x},\tilde{y})\\
		&\qquad\times w_{s,a}(t,\tilde{x})w_{s,a}(t,\tilde{y})
		\dd\tilde{x}\dd\tilde{y}
		=0.
	\end{aligned}
	\]
	Since $\Gamma$ is conserved, dividing by $2\Gamma R_a^2$ yields \eqref{3.66}.
\end{proof}

The identities \eqref{3.65} and \eqref{3.66} involve only the background velocity $v_{b,a}$.
In view of the Green kernel expansion \eqref{Green-kernel}, we define the modified energy
\begin{equation}\label{3.67}
	H_a:=\frac{2\pi E_a}{\Gamma^2R_a}-\log R_a.
\end{equation}
The following lemma estimates the evolution of $H_a$ and its difference from the logarithmic energy $\mathcal L(w_{s,a})$.

\begin{lemma}
	\label{lem3.8}
	Let $E_a$ and $R_a$ be defined in Lemma~\ref{lem3.7}, and let $H_a$ be given by \eqref{3.67}.
	Fix a compact set $K\subset\Pi$ and a bounded open set $K_1$ such that $K\subset K_1\subset\Pi$.
	Suppose that \eqref{3.62} holds for some $d_a>0$ and a constant $D>0$ independent of $a$, and that
	\[
	\sup_{0\le t\le T_M}
	\|v_{b,a}(t)\|_{C^1(K_1)}\le L
	\]
	for some $L>0$ independent of $a$.
	For $0<a<1/2$ and sufficiently small $d_a$, we have, for $0\le t\le T_M$,
	\begin{equation}\label{3.68}
		\frac{\mathrm d H_a}{\mathrm d t}(t)
		\ge
		-\max\left\{0,
		\sup_{\tilde{x}\in D_{d_a}(X_a(t))}
		\lambda_{\max}\bigl(\sym\nabla_{r,z}v_{b,a}(t,\tilde{x})\bigr)
		\right\}
		-C\mathcal E_a,
	\end{equation}
	where
	\begin{equation}\label{3.69}
		\mathcal E_a:=
		d_a\bigl(1+D+\log(1/a)\bigr)
		+d_a(1+|\log d_a|).
	\end{equation}
	Moreover,
	\begin{equation}\label{3.70}
		|H_a(t)-\mathcal L(w_{s,a}(t))-c_*|
		\le C\mathcal E_a,
	\end{equation}
	where $c_*$ is the constant in \eqref{Green-kernel}, and $C$ depends only on $K$, $K_1$, and $L$, but not on $a$, $\Gamma$, or $D$.
\end{lemma}

\begin{proof}
	For brevity, we suppress the time arguments throughout the proof.
	The Green kernel expansion \eqref{Green-kernel} gives
	\[
	2\pi G(\tilde{x},\tilde{y})
	=\sqrt{rr'}\,\ell(\tilde{x},\tilde{y})+\mathcal R(\tilde{x},\tilde{y}),
	\qquad
	\ell(\tilde{x},\tilde{y})
	:=\log\frac1{|\tilde{x}-\tilde{y}|}
	+\frac12\log(rr')+c_*,
	\]
	where $\mathcal R$ is the remainder in \eqref{Green-kernel}.
	Set
	\[
	\mathcal D_a:=
	v_{b,a}(\tilde{x})\cdot\nabla_{\tilde{x}}
	+v_{b,a}(\tilde{y})\cdot\nabla_{\tilde{y}},
	\qquad
	D_{v_{b,a}}(\tilde{x},\tilde{y}):=
	\frac{(v_{b,a}(\tilde{x})-v_{b,a}(\tilde{y}))\cdot(\tilde{x}-\tilde{y})}
	{|\tilde{x}-\tilde{y}|^2}.
	\]
	A direct calculation gives
	\[
	\mathcal D_a\sqrt{rr'}
	=\frac{\sqrt{rr'}}2
	\left(\frac{v_{b,a}^r(\tilde{x})}{r}
	+\frac{v_{b,a}^r(\tilde{y})}{r'}\right),
	\qquad
	\mathcal D_a\ell
	=\frac12\left(
	\frac{v_{b,a}^r(\tilde{x})}{r}
	+\frac{v_{b,a}^r(\tilde{y})}{r'}
	\right)-D_{v_{b,a}}.
	\]
	Differentiating \eqref{3.67} with respect to time yields
	\[
	\frac{\mathrm dH_a}{\mathrm dt}
	=\frac{2\pi}{\Gamma^2R_a}\frac{\mathrm dE_a}{\mathrm dt}
	-\frac1{R_a}\frac{\mathrm dR_a}{\mathrm dt}
	\left(\frac{2\pi E_a}{\Gamma^2R_a}+1\right).
	\]
	Substituting \eqref{3.65} and the Green kernel expansion, we obtain
	\begin{equation}\label{3.71}
		\begin{aligned}
			\frac{\mathrm dH_a}{\mathrm dt}
			&=-\frac1{\Gamma^2}\iint_{\Pi\times\Pi}
			\frac{\sqrt{rr'}}{R_a}
			D_{v_{b,a}}(\tilde{x},\tilde{y})
			w_{s,a}(\tilde{x})w_{s,a}(\tilde{y})
			\dd\tilde{x}\dd\tilde{y}\\
			&\quad+\frac1{\Gamma^2}\iint_{\Pi\times\Pi}
			\Bigg[
			\frac{\sqrt{rr'}}{R_a}
			\left(
			\frac{v_{b,a}^r(\tilde{x})}{2r}
			+\frac{v_{b,a}^r(\tilde{y})}{2r'}
			-\frac1{R_a}\frac{\mathrm dR_a}{\mathrm dt}
			\right)\ell\\
			&\qquad\qquad
			+\frac{\mathcal D_a\sqrt{rr'}}{R_a}
			-\frac1{R_a}\frac{\mathrm dR_a}{\mathrm dt}
			+\frac1{R_a}
			\left(
			\mathcal D_a\mathcal R
			-\frac1{R_a}\frac{\mathrm dR_a}{\mathrm dt}\mathcal R
			\right)
			\Bigg]
			w_{s,a}(\tilde{x})w_{s,a}(\tilde{y})
			\dd\tilde{x}\dd\tilde{y}.
		\end{aligned}
	\end{equation}
	
	By \eqref{3.62}, the radial coordinates of points in $\supp w_{s,a}$ differ by at most $2d_a$.
	Since $R_a$ lies between the minimum and maximum radial coordinates on the support and $K$ stays away from the symmetry axis, for $\tilde{x},\tilde{y}\in\supp w_{s,a}$ and sufficiently small $d_a$,
	\begin{equation}\label{3.72}
		|r-R_a|\le2d_a,
		\qquad
		\left|\frac{\sqrt{rr'}}{R_a}-1\right|
		+\left|\frac12\log\frac{rr'}{R_a^2}\right|
		\le Cd_a.
	\end{equation}
	Moreover, \eqref{3.66} gives
	\[
	\frac1{R_a}\frac{\mathrm dR_a}{\mathrm dt}
	=\frac1\Gamma\int_\Pi
	\frac{v_{b,a}^r(\tilde{x})}{r}
	\frac{r^2}{R_a^2}w_{s,a}(\tilde{x})\dd\tilde{x},
	\qquad
	\frac1\Gamma\int_\Pi
	\frac{r^2}{R_a^2}w_{s,a}(\tilde{x})\dd\tilde{x}=1.
	\]
	Thus $\frac1{R_a}\frac{\mathrm dR_a}{\mathrm dt}$ is a weighted average of $v_{b,a}^r/r$.
	The uniform $C^1$ bound for $v_{b,a}$ and \eqref{3.62} imply
	\begin{align}\label{3.73}
		\left|\frac1{R_a}\frac{\mathrm dR_a}{\mathrm dt}\right|\le C,
		\qquad
		\left|
		\frac12\left(
		\frac{v_{b,a}^r(\tilde{x})}{r}
		+\frac{v_{b,a}^r(\tilde{y})}{r'}
		\right)
		-\frac1{R_a}\frac{\mathrm dR_a}{\mathrm dt}
		\right|\le Cd_a.
	\end{align}
	Combining \eqref{3.73} with \eqref{3.72} and the formula for $\mathcal D_a\sqrt{rr'}$ above gives
	\begin{equation}\label{3.74}
	\left|
	\frac{\mathcal D_a\sqrt{rr'}}{R_a}
	-\frac1{R_a}\frac{\mathrm dR_a}{\mathrm dt}
	\right|\le Cd_a.
	\end{equation}
	
	The $L^\infty$ bound in \eqref{3.62} gives, for every $\tilde{x}\in\Pi$,
	\[
	\frac1\Gamma\int_\Pi
	\log_+\frac a{|\tilde{x}-\tilde{y}|}
	w_{s,a}(\tilde{y})\dd\tilde{y}
	\le Da^{-2}\int_{|h|<a}\log\frac a{|h|}\dd h
	=\frac{\pi D}{2}.
	\]
	For sufficiently small $d_a$, all pairwise distances on $\supp w_{s,a}$ are less than one.
	Since
	\[
	\log\frac1{|\tilde{x}-\tilde{y}|}
	\le\log\frac1a+\log_+\frac a{|\tilde{x}-\tilde{y}|},
	\]
	and the radial logarithms are bounded on $K$, we obtain
	\begin{equation}\label{3.75}
		\frac1{\Gamma^2}\iint_{\Pi\times\Pi}
		|\ell(\tilde{x},\tilde{y})|
		w_{s,a}(\tilde{x})w_{s,a}(\tilde{y})
		\dd\tilde{x}\dd\tilde{y}
		\le\log\frac1a+\frac{\pi D}{2}+C_K.
	\end{equation}
	By \eqref{3.73}, \eqref{3.72}, and \eqref{3.75},
	\begin{equation}\label{3.76}
		\begin{aligned}
			&\Biggl|\frac1{\Gamma^2}\iint_{\Pi\times\Pi}
			\frac{\sqrt{rr'}}{R_a}
			\left(
			\frac{v_{b,a}^r(\tilde{x})}{2r}
			+\frac{v_{b,a}^r(\tilde{y})}{2r'}
			-\frac1{R_a}\frac{\mathrm dR_a}{\mathrm dt}
			\right)\\
			&\qquad\quad\times\ell(\tilde{x},\tilde{y})
			w_{s,a}(\tilde{x})w_{s,a}(\tilde{y})
			\dd\tilde{x}\dd\tilde{y}\Biggr|
			\le Cd_a\bigl(1+D+\log(1/a)\bigr).
		\end{aligned}
	\end{equation}
	
	Integrating \eqref{3.74} against $\Gamma^{-2}w_{s,a}(\tilde{x})w_{s,a}(\tilde{y})\dd\tilde{x}\dd\tilde{y}$ and using \eqref{circulation}, we obtain
	\[
	\left|
	\frac1{\Gamma^2}\iint_{\Pi\times\Pi}
	\left(
	\frac{\mathcal D_a\sqrt{rr'}}{R_a}
	-\frac1{R_a}\frac{\mathrm dR_a}{\mathrm dt}
	\right)
	w_{s,a}(\tilde{x})w_{s,a}(\tilde{y})
	\dd\tilde{x}\dd\tilde{y}
	\right|
	\le Cd_a.
	\]
	
	The bounds for $\mathcal R$ and $\nabla_{\tilde{x},\tilde{y}}\mathcal R$ in \eqref{2.8}, the uniform $C^1$ bound for $v_{b,a}$, and \eqref{3.66} give
	\[
	\left|
	\mathcal D_a\mathcal R(\tilde{x},\tilde{y})
	-\frac1{R_a}\frac{\mathrm dR_a}{\mathrm dt}
	\mathcal R(\tilde{x},\tilde{y})
	\right|
	\le C|\tilde{x}-\tilde{y}|
	\bigl(1+|\log|\tilde{x}-\tilde{y}||\bigr).
	\]
	Since $|\tilde{x}-\tilde{y}|\le2d_a$ on $\supp w_{s,a}$ and $R_a$ is bounded away from zero,
	\[
	\begin{aligned}
		&\Biggl|
		\frac1{\Gamma^2R_a}\iint_{\Pi\times\Pi}
		\left(
		\mathcal D_a\mathcal R
		-\frac1{R_a}\frac{\mathrm dR_a}{\mathrm dt}\mathcal R
		\right)
		w_{s,a}(\tilde{x})w_{s,a}(\tilde{y})
		\dd\tilde{x}\dd\tilde{y}
		\Biggr|\\
		&\qquad\le
		\frac C{\Gamma^2}\iint_{\Pi\times\Pi}
		|\tilde{x}-\tilde{y}|
		\bigl(1+|\log|\tilde{x}-\tilde{y}||\bigr)
		w_{s,a}(\tilde{x})w_{s,a}(\tilde{y})
		\dd\tilde{x}\dd\tilde{y}\\
		&\qquad\le Cd_a(1+|\log d_a|).
	\end{aligned}
	\]
	In \eqref{3.71}, \eqref{3.76} bounds the term containing $\ell$. The remaining radial term contributes $O(d_a)$ and the Green kernel remainder contributes $O(d_a(1+|\log d_a|))$. Hence
	\begin{equation}\label{3.77}
		\left|
		\frac{\mathrm dH_a}{\mathrm dt}
		+\frac1{\Gamma^2}\iint_{\Pi\times\Pi}
		\frac{\sqrt{rr'}}{R_a}
		D_{v_{b,a}}(\tilde{x},\tilde{y})
		w_{s,a}(\tilde{x})w_{s,a}(\tilde{y})
		\dd\tilde{x}\dd\tilde{y}
		\right|
		\le C\mathcal E_a.
	\end{equation}
	
	For distinct $\tilde{x},\tilde{y}\in\supp w_{s,a}$, set $e=(\tilde{x}-\tilde{y})/|\tilde{x}-\tilde{y}|$.
	Since the disk $D_{d_a}(X_a(t))$ is convex and contains $\supp w_{s,a}$, the fundamental theorem of calculus gives
	\[
	D_{v_{b,a}}(\tilde{x},\tilde{y})
	=\int_0^1
	e^\top\sym\nabla_{r,z}v_{b,a}
	\bigl(\tilde{y}+s(\tilde{x}-\tilde{y})\bigr)e\dd s\le
	\sup_{\tilde{z}\in D_{d_a}(X_a(t))}
	\lambda_{\max}
	\bigl(\sym\nabla_{r,z}v_{b,a}(\tilde{z})\bigr).
	\]
	Cauchy--Schwarz and the definition of $R_a$ yield
	\[
	\frac1{\Gamma^2}\iint_{\Pi\times\Pi}
	\frac{\sqrt{rr'}}{R_a}
	w_{s,a}(\tilde{x})w_{s,a}(\tilde{y})
	\dd\tilde{x}\dd\tilde{y}
	=\frac1{R_a}
	\left(\frac1\Gamma\int_\Pi\sqrt r\,w_{s,a}\dd\tilde{x}\right)^2\le\frac1{\Gamma R_a}\int_\Pi rw_{s,a}\dd\tilde{x}
	\le1.
	\]
	Since $w_{s,a}\ge0$ and $\sqrt{rr'}/R_a>0$, we obtain
	\begin{equation}\label{3.78}
		\begin{aligned}
			&-\frac1{\Gamma^2}\iint_{\Pi\times\Pi}
			\frac{\sqrt{rr'}}{R_a}
			D_{v_{b,a}}(\tilde{x},\tilde{y})
			w_{s,a}(\tilde{x})w_{s,a}(\tilde{y})
			\dd\tilde{x}\dd\tilde{y}\\
			&\qquad\ge
			-\max\left\{0,
			\sup_{\tilde{z}\in D_{d_a}(X_a(t))}
			\lambda_{\max}
			\bigl(\sym\nabla_{r,z}v_{b,a}(\tilde{z})\bigr)
			\right\}.
		\end{aligned}
	\end{equation}
	Combining \eqref{3.77} and \eqref{3.78} yields \eqref{3.68}.
	
	Finally, \eqref{Green-kernel} and \eqref{3.67} give
	\[
	\begin{aligned}
		&H_a-\mathcal L(w_{s,a})-c_*\\
		&\quad=\frac1{\Gamma^2}\iint_{\Pi\times\Pi}
		\Bigg[
		\left(\frac{\sqrt{rr'}}{R_a}-1\right)
		\ell(\tilde{x},\tilde{y})
		+\frac12\log\frac{rr'}{R_a^2}
		+\frac{\mathcal R(\tilde{x},\tilde{y})}{R_a}
		\Bigg]
		w_{s,a}(\tilde{x})w_{s,a}(\tilde{y})
		\dd\tilde{x}\dd\tilde{y}.
	\end{aligned}
	\]
	The first bound in \eqref{2.8} and the lower bound for $R_a$ give, for $\tilde{x},\tilde{y}\in\supp w_{s,a}$,
	\[
	\frac{|\mathcal R(\tilde{x},\tilde{y})|}{R_a}
	\le Cd_a^2(1+|\log d_a|).
	\]
	Applying \eqref{3.72}, \eqref{3.75}, and \eqref{circulation}, we obtain
	\[
	|H_a-\mathcal L(w_{s,a})-c_*|
	\le Cd_a\bigl(1+D+\log(1/a)\bigr)
	+Cd_a^2(1+|\log d_a|)\le C\mathcal E_a,
	\]
	which proves \eqref{3.70}.
\end{proof}

\begin{proof}[Proof of Proposition~\ref{prop3.6}]
	Fix $M$. As $a\to0$, the assumption
	$d_a\log(1/a)\to0$ gives $d_a\to0$ and
	$\mathcal E_a\to0$ in \eqref{3.69}.
	The convergence in \eqref{3.63}
	supplies the uniform $C^1(K_1)$ bound required
	in Lemma~\ref{lem3.8}.
	
	Set
	\[
	\varepsilon_a:=
	\sup_{0\le t\le T_M}
	\|v_{b,a}(t)-U_M(t)\|_{C^1(K_1)},
	\qquad
	\eta_a:=
	\sup_{0\le t\le T_M}|X_a(t)-X_M(t)|.
	\]
	Both quantities tend to zero by
	\eqref{3.63}.
	For every $\tilde{x}\in D_{d_a}(X_a(t))$,
	\[
	|\tilde{x}-X_M(t)|\le d_a+\eta_a.
	\]
	Moreover, $X_M(t)\in K$ since $K$ is closed.
	By uniform continuity of $\nabla_{r,z}U_M$
	on $[0,T_M]\times K$ and
	\eqref{3.22}, we have
	\[
	\begin{aligned}
		&\left|
		\lambda_{\max}(\sym\nabla_{r,z}v_{b,a})(t,\tilde{x})
		-\lambda_{\max}(\sym\nabla_{r,z}U_M)(t,X_M(t))
		\right|\\
		&\qquad\le
		C\varepsilon_a+\omega_M(d_a+\eta_a)
		=o_M(1),
	\end{aligned}
	\]
	uniformly in $t$ and $\tilde{x}$, where
	$\omega_M$ is a uniform modulus of continuity
	satisfying $\omega_M(s)\to0$ as $s\to0$.
	
	Since $\lambda_{\max}(\sym\nabla_{r,z}U_M)(t,X_M(t))>0$
	by \eqref{3.7}, it follows that
	\[
	\max\left\{0,
	\sup_{\tilde{x}\in D_{d_a}(X_a(t))}
	\lambda_{\max}
	(\sym\nabla_{r,z}v_{b,a})(t,\tilde{x})
	\right\}\le
	\lambda_{\max}
	(\sym\nabla_{r,z}U_M)(t,X_M(t))
	+o_M(1),
	\]
	uniformly on $[0,T_M]$.
	Integrating \eqref{3.68}
	over this fixed interval and using the definition
	of $J_M$, we obtain
	\[
	H_a(T_M)\ge H_a(0)-J_M-o_M(1),
	\]
	where we have used $\mathcal E_a\to0$.
	
	Finally, \eqref{3.70} at
	$t=0$ and $t=T_M$ gives
	\[
	\begin{aligned}
		\mathcal L(w_{s,a}(T_M))
		&\ge H_a(T_M)-c_*-C\mathcal E_a\\
		&\ge \mathcal L(w_{s,a}(0))
		-J_M-o_M(1)-2C\mathcal E_a.
	\end{aligned}
	\]
	Since $\mathcal E_a\to0$, this proves
	\eqref{log-energy}.
\end{proof}

\section{Proof of the main theorem}
\label{proof}

We first establish arbitrarily large Euler $L^p$
amplification using the expanding vortex ring.
We then transfer this amplification to the
Navier--Stokes equations through compact
approximation, the inviscid limit, and rescaling.

\subsection{Large $L^p$-norm growth for the Euler equations}

The expansion and concentration estimates
from Section~\ref{expansion},
together with Lemmas~\ref{log-bound}
and \ref{Stokes}, yield the following result.
\begin{theorem}\label{thm4.1}
	Let $2<p<3$ and $A>1$. There exist $M\ge2$ and $a>0$ such that the smooth axisymmetric solution $U_a$ of \eqref{Euler} constructed in Section~\ref{expansion} is swirl-free and satisfies
	\[
	\|U_a(T_M)\|_{L^p(\R^3)}>A\|U_a(0)\|_{L^p(\R^3)}>0.
	\]
	Moreover, $U_a$ has finite kinetic energy and smooth, compactly supported vorticity on $[0,T_M]$.
\end{theorem}

\begin{proof}
	Fix $p\in(2,3)$ and choose
	\begin{equation}\label{4.1}
		1<\kappa<\sigma<\frac1{p-2},\qquad 0<\gamma<1-\frac2p,\qquad 0<\beta<\frac\gamma2.
	\end{equation}
	Such parameters exist since $2<p<3$. The profile $f$ in \eqref{ring-data} is fixed independently of $M$.
	
	For each $M\ge2$, let $U_M$, $X_M=(R_M,Z_M)$, and $T_M$ be given by Proposition~\ref{prop3.1}. By \eqref{3.4} and \eqref{3.7},
	\[
	R_M(T_M)\ge\tfrac12 MR_M(0),\qquad J_M\le\kappa\log M,
	\]
	where $MR_M(0)>0$ is independent of $M$ by construction.
	
	Set $\Gamma=a^\gamma$ and let $U_a$ be the smooth solution of \eqref{Euler} with initial data given by \eqref{ring-data} and \eqref{3.25}. Proposition~\ref{prop3.3} localizes the vortex ring near $X_M(t)$ and gives the background velocity estimate \eqref{3.29}. In particular, \eqref{3.28} yields
	\begin{equation}\label{4.2}
		\|w_{s,a}(t)\|_{L^\infty(\Pi)}\le 6\Gamma\|f\|_\infty Ma^{-2},\qquad 0\le t\le T_M.
	\end{equation}
	
	Let $X_a$ be the background trajectory introduced in Lemma~\ref{lem3.5}. Since $\beta<\gamma$, estimates \eqref{3.58} and \eqref{3.28} give, after enlarging $C_M$,
	\[
	\sup_{0\le t\le T_M}|X_a(t)-X_M(t)|\le C_Ma^\gamma,\qquad \supp w_{s,a}(t)\subset D_{C_Ma^\beta}(X_a(t)).
	\]
	Together with \eqref{4.2}, these bounds give \eqref{3.62} with $d_a=C_Ma^\beta$ and $D=6\|f\|_\infty M$. For each fixed $M$, \eqref{3.5} ensures that the disks lie in a compact set $K\subset\Pi$ for sufficiently small $a$. Choose a bounded open neighborhood $K_1$ of $K$ with $\overline{K_1}\subset\Pi$.
	
	The estimates \eqref{3.29} and \eqref{3.58} also give the convergence in \eqref{3.63}. For fixed $M$,
	\begin{equation}\label{4.3}
		d_a\bigl(1+D+\log(1/a)\bigr)\le C_Ma^\beta(1+\log(1/a))\longrightarrow0\qquad\text{as }a\to0.
	\end{equation}
	Here and below, $C_M$ may change from line to line but is independent of $a$.
	
	The initial scaling in \eqref{ring-data} gives
	\[
	\mathcal L(w_{s,a}(0))=\log\frac1a+\mathcal L(f).
	\]
	For each fixed $M$, take $a$ small enough that the error in \eqref{log-energy} has absolute value at most one. Proposition~\ref{prop3.6} and $J_M\le\kappa\log M$ then give
	\begin{equation}\label{4.4}
		\mathcal L(w_{s,a}(T_M))\ge\log\frac1a-\kappa\log M-C_1,
	\end{equation}
	where $C_1=1+|\mathcal L(f)|$ is independent of $M$.
	
	Set $b=aM^\sigma$ and
	\[
	Q_b:=\frac1\Gamma\sup_{\tilde y\in\R^2}\int_{D_b(\tilde y)}w_{s,a}(T_M,\tilde x)\dd\tilde x.
	\]
	By \eqref{4.2},
	\[
	\log\left(b\sqrt{\frac{\pi\|w_{s,a}(T_M)\|_\infty}{\Gamma}}\right)\le(\sigma+\tfrac12)\log M+\tfrac12\log(6\pi\|f\|_\infty).
	\]
	Since $\int_{\R^2} f=1$ and $\supp f\subset D_1(0)$, we have $\|f\|_\infty\ge1/\pi$. Combining \eqref{2.14} with \eqref{4.4}, we obtain
	\[
	(\sigma-\kappa)\log M-C_1-1\le Q_b\bigl[(\sigma+\tfrac12)\log M+\tfrac12\log(6\pi\|f\|_\infty)\bigr].
	\]
	Since $\sigma>\kappa$, there exists $M_0\ge2$, independent of $a$, such that for every $M\ge M_0$ and all sufficiently small $a$,
	\begin{equation}\label{4.5}
		Q_b\ge\frac{(\sigma-\kappa)\log M-C_1-1}{(\sigma+1/2)\log M+\tfrac12\log(6\pi\|f\|_\infty)}\ge m:=\frac{\sigma-\kappa}{2\sigma+1}>0.
	\end{equation}
	
	Since $w_{s,a}(T_M)$ is integrable and compactly supported, the map
	\[
	\tilde y\longmapsto\int_{D_b(\tilde y)}w_{s,a}(T_M,\tilde x)\dd\tilde x
	\]
	is continuous and vanishes at infinity. Let $Y_a$ attain the supremum in $Q_b$ and write $Y_a^r$ for its radial coordinate.
	
	Let $Y_a$ be a maximizer and denote its radial coordinate by $Y_a^r$. Then $D_b(Y_a)$ contains at least $m\Gamma$ of the circulation and intersects $\supp w_{s,a}(T_M)$. By \eqref{3.28},
	\[
	|Y_a-X_M(T_M)|\le b+C_Ma^\beta\longrightarrow0\qquad\text{as }a\to0
	\]
	for fixed $M$. It follows from \eqref{3.4} that
	\[
	Y_a^r\ge\tfrac13 MR_M(0),\qquad b<\tfrac1{12}MR_M(0)
	\]
	for sufficiently small $a$, so $b<Y_a^r/4$. Moreover, for $\tilde x\in D_{2b}(Y_a)$,
	\[
	|\tilde x-X_M(T_M)|\le 3b+C_Ma^\beta.
	\]
	For $a$ sufficiently small that $3b+C_Ma^\beta<c_M$, \eqref{3.31} implies that $D_{2b}(Y_a)$ is disjoint from $\supp w_{b,a}(T_M)$.

	Since $w_{s,a}\ge0$, for every $\rho\in[b,2b]$,
	\[
	\int_{D_\rho(Y_a)}(w_{b,a}+w_{s,a})(T_M,r,z)\dd r\dd z=\int_{D_\rho(Y_a)}w_{s,a}(T_M,r,z)\dd r\dd z\ge m\Gamma.
	\]
	Applying Lemma~\ref{Stokes} to $U_a(T_M)$, we obtain
	\[
	\|U_a(T_M)\|_p^p\ge c_pY_a^r(m\Gamma)^p\int_b^{2b}\rho^{1-p}\dd\rho\ge c_pMR_M(0)(m\Gamma)^pb^{2-p}.
	\]
	Taking the $p$th root and recalling $b=aM^\sigma$, we have
	\begin{equation}\label{4.6}
		\|U_a(T_M)\|_p\ge c_pm\Gamma(MR_M(0))^{1/p}(aM^\sigma)^{2/p-1}.
	\end{equation}
	
	We next estimate the initial velocity. Put $\delta=a/R_M(0)<1/8$. After translating the ring to height zero and rescaling its radius and circulation to one, we write the azimuthal vorticity as
	\[
	\widetilde w_{s,\delta}(r,z)=\delta^{-2}f\left(\frac{r-1}{\delta},\frac z\delta\right).
	\]
	Let $\widetilde v_{s,\delta}$ be the velocity induced by $\widetilde w_{s,\delta}\mathbf e_\theta$. Rescaling the Biot--Savart law gives
	\begin{equation}\label{4.7}
		\|v_{s,a}(0)\|_p=\Gamma R_M(0)^{3/p-1}\|\widetilde v_{s,\delta}\|_p.
	\end{equation}
	
	Write $d(x)=\operatorname{dist}(x,\{r=1,z=0\})$. When $d(x)<1/2$ and $\tilde y\in\supp\widetilde w_{s,\delta}$, both $r$ and $r'$ belong to $[1/2,3/2]$. Using $1-\cos\theta\ge c\theta^2$ for $|\theta|\le\pi$, we have
	\[
	\int_{-\pi}^{\pi}\frac{\dd\theta}{(r-r')^2+(z-z')^2+2rr'(1-\cos\theta)}\le\frac{C}{|(r,z)-(r',z')|}.
	\]
	The Biot--Savart formula \eqref{Biot-Savart} therefore gives
	\[
	|\widetilde v_{s,\delta}(x)|\le C\int_\Pi\frac{\widetilde w_{s,\delta}(\tilde y)}{|\tilde x-\tilde y|}\dd\tilde y\le\frac{C_f}{\delta+d(x)},\qquad d(x)<\tfrac12.
	\]
	Indeed, if $d(x)\le2\delta$, we use
	\[
	\|\widetilde w_{s,\delta}\|_\infty\le\|f\|_\infty\delta^{-2}
	\]
	and integrate $|h|^{-1}$ over $D_{3\delta}(0)$ to obtain $C_f\delta^{-1}$. If $d(x)>2\delta$, the distance from $\tilde x$ to $\supp\widetilde w_{s,\delta}$ is at least $d(x)/2$, and $\int_\Pi\widetilde w_{s,\delta}\dd r\dd z=1$.
	
	For $d(x)\ge1/2$, the distance from $x$ to the vorticity support is at least $1/2-\delta\ge3/8$. Hence $\widetilde v_{s,\delta}$ is uniformly bounded on bounded sets by \eqref{Biot-Savart}. Moreover, $\widetilde w_{s,\delta}\mathbf e_\theta$ is supported in $B_2$ and its $L^1(\R^3)$ norm is bounded independently of $\delta$. Thus
	\[
	|\widetilde v_{s,\delta}(x)|\le C_f|x|^{-2}\qquad\text{for }|x|\ge3.
	\]
	Integrating in cylindrical coordinates for $d(x)<1/2$ and in spherical coordinates for $|x|\ge3$, we obtain
	\[
	\|\widetilde v_{s,\delta}\|_p^p\le C_{p,f}\left[\int_0^{1/2}\frac{s}{(\delta+s)^p}\dd s+1+\int_3^\infty s^{2-2p}\dd s\right]\le C_{p,f}\delta^{2-p},
	\]
	where we used $p>2$. Returning to the original scale through \eqref{4.7}, we obtain
	\[
	\|v_{s,a}(0)\|_p\le C_{p,f}\Gamma R_M(0)^{3/p-1}\bigl(a/R_M(0)\bigr)^{2/p-1}=C_{p,f}\Gamma R_M(0)^{1/p}a^{2/p-1}.
	\]
	Thus \eqref{3.25} and the triangle inequality give
	\begin{equation}\label{4.8}
		\|U_a(0)\|_p\le\|U_M(0)\|_p+C_{p,f}\Gamma R_M(0)^{1/p}a^{2/p-1}.
	\end{equation}
	
	Since $\gamma<1-2/p$,
	\[
	\Gamma a^{2/p-1}=a^{\gamma+2/p-1}\longrightarrow\infty\qquad\text{as }a\to0.
	\]
	For each fixed $M$, we may therefore take $a$ sufficiently small that
	\[
	\|U_M(0)\|_p\le C_{p,f}\Gamma R_M(0)^{1/p}a^{2/p-1}.
	\]
	It follows from \eqref{4.8} that
	\[
	\|U_a(0)\|_p\le 2C_{p,f}\Gamma R_M(0)^{1/p}a^{2/p-1}.
	\]
	The initial velocity is nonzero since the ring has nonzero vorticity supported away from the background vorticity. Combining this upper bound with \eqref{4.6}, we obtain
	\begin{equation}\label{4.9}
		\frac{\|U_a(T_M)\|_p}{\|U_a(0)\|_p}\ge c_{p,f}mM^{1/p+\sigma(2/p-1)}=c_{p,f}mM^{[1-\sigma(p-2)]/p}.
	\end{equation}
	The factors $R_M(0)^{1/p}$ cancel, and $c_{p,f}m$ is independent of $M$ and $a$. By \eqref{4.1}, the exponent is positive. Choose $M\ge M_0$ so that the right-hand side exceeds $A$, then take $a$ sufficiently small for this $M$.
\end{proof}

\subsection{Compactly supported initial data and the inviscid limit}

The solution of the Euler equations in Theorem~\ref{thm4.1} has smooth, compactly supported vorticity, but its initial velocity need not have compact support.
We first approximate the initial velocity by smooth divergence-free fields of compact support and show that the resulting solutions remain close to the original one on $[0,T_M]$.
We then establish the inviscid limit for the approximating data.

\begin{lemma}
	\label{lem4.2}
	Let $U_a$ be the smooth Euler solution of
	\eqref{Euler} given by
	Theorem~\ref{thm4.1}.
	There exist smooth compactly supported,
	divergence-free, axisymmetric initial velocities
	$U_{a,R}(0)\in C_c^\infty(\R^3;\R^3)$
	without swirl such that, for every integer $s\ge3$
	and $2\le p\le\infty$,
	\begin{equation}\label{4.10}
		\|U_{a,R}(0)-U_a(0)\|_{H^s(\R^3)}
		+\|U_{a,R}(0)-U_a(0)\|_{L^p(\R^3)}
		\to0
		\quad\text{as }R\to\infty.
	\end{equation}
	The corresponding Euler solutions $U_{a,R}$
	are globally smooth and satisfy
	\begin{equation}\label{4.11}
		\sup_{0\le t\le T_M}
		\|U_{a,R}(t)-U_a(t)\|_{H^s(\R^3)}
		\to0
		\quad\text{as }R\to\infty.
	\end{equation}
	Consequently, as $R\to\infty$,
	\[
	U_{a,R}\to U_a
	\quad\text{in }C([0,T_M];L^p(\R^3))
	\quad\text{for every }2\le p\le\infty.
	\]
\end{lemma}

\begin{proof}
	Write $\Omega_a(0)=\nabla\times U_a(0)$ and set $\mathcal A=(-\Delta)^{-1}\Omega_a(0)$. Since $U_a(0)$ is divergence free and has finite energy, the Biot--Savart representation \eqref{Biot-Savart} gives $U_a(0)=\nabla\times\mathcal A$. Moreover, $\Omega_a(0)$ is divergence free and compactly supported, so
	\[
	\int_{\R^3}\Omega_{a,j}(0,x)\dd x
	=\int_{\R^3}\operatorname{div}\bigl(x_j\Omega_a(0,x)\bigr)\dd x=0,
	\qquad j=1,2,3.
	\]
	Consequently, for sufficiently large $|x|$,
	\[
	\mathcal A(x)=\frac1{4\pi}\int_{\R^3}\left(\frac1{|x-y|}-\frac1{|x|}\right)\Omega_a(0,y)\dd y.
	\]
	The cancellation and compact support of $\Omega_a(0)$ imply, for every integer $k\ge0$,
	\[
	|\nabla^k\mathcal A(x)|\le C_k|x|^{-2-k},
	\qquad
	|\nabla^kU_a(0,x)|\le C_k|x|^{-3-k}.
	\]
	
	Choose a smooth radial cutoff $\chi$ equal to one on $B_1$ and zero outside $B_2$, and set $\chi_R(x)=\chi(x/R)$. Define
	\begin{equation}\label{4.12}
		U_{a,R}(0):=\nabla\times(\chi_R\mathcal A)
		=\chi_RU_a(0)+\nabla\chi_R\times\mathcal A.
	\end{equation}
	This field is smooth, compactly supported, and divergence free. 
	Since $\mathcal A=(\psi_a(0,r,z)/r)\mathbf e_\theta$ for $r>0$ and $\chi_R$ is radial, the field $U_{a,R}(0)=\nabla\times(\chi_R\mathcal A)$ is also axisymmetric without swirl.
	
	By \eqref{4.12},
	\[
	U_{a,R}(0)-U_a(0)
	=(\chi_R-1)U_a(0)+\nabla\chi_R\times\mathcal A.
	\]
	Using the decay estimates above and $|\nabla^k\chi_R|\le C_kR^{-k}$, we obtain
	\begin{equation}\label{4.13}
		\|\nabla^k(U_{a,R}(0)-U_a(0))\|_{L^p(\R^3)}
		\le C_{k,p,U_a(0)}R^{3/p-3-k},
		\qquad 2\le p\le\infty.
	\end{equation}
	Indeed, the terms involving derivatives of $\chi_R$ are supported in $R\le|x|\le2R$ and bounded by $C_kR^{-3-k}$, while the remaining tail satisfies $|\nabla^kU_a(0,x)|\le C_k|x|^{-3-k}$. Taking $p=2$ for $0\le k\le s$ and $k=0$ for the prescribed $p$ proves \eqref{4.10}.
	
	The vorticity of $U_{a,R}(0)$ is smooth and compactly supported. Near the symmetry axis, the velocity components have the form
	\[
	U_{a,R}^r=rF(r^2,z),
	\qquad
	U_{a,R}^z=H(r^2,z),
	\]
	with smooth functions $F$ and $H$. Thus the relative vorticity $\omega_{a,R}^\theta/r$ extends smoothly across the axis, and Lemma~\ref{lem2.1} gives a global smooth Euler solution $U_{a,R}$ without swirl.
	
	Set $v_{a,R}=U_{a,R}-U_a$. Subtracting the Euler equations gives
	\[
	\partial_tv_{a,R}
	+U_{a,R}\cdot\nabla v_{a,R}
	+v_{a,R}\cdot\nabla U_a
	+\nabla(P_{a,R}-P_a)=0,
	\qquad \nabla\cdot v_{a,R}=0.
	\]
	For every integer $s\ge3$, the standard $H^s$ commutator and product estimates yield
	\[
	\frac{\dd}{\dd t}\|v_{a,R}\|_{H^s}
	\le C_s\bigl(\|U_a\|_{H^{s+1}}+\|v_{a,R}\|_{H^s}\bigr)\|v_{a,R}\|_{H^s}.
	\]
	Since $U_a$ is smooth on $[0,T_M]$, its $H^{s+1}$ norm is bounded there.
	
	Let $\tau\le T_M$ be the first time at which $\|v_{a,R}(\tau)\|_{H^s}=1$, or $\tau=T_M$ if the norm remains below one. Gr\"onwall's inequality gives
	\[
		\sup_{0\le t\le\tau}\|v_{a,R}(t)\|_{H^s}
		\le C_{s,T_M,U_a}\|U_{a,R}(0)-U_a(0)\|_{H^s}
		\longrightarrow0
	\]
	as $R\to\infty$, by \eqref{4.10}. Choose $R$ so large that $C_{s,T_M,U_a}\|U_{a,R}(0)-U_a(0)\|_{H^s}<1/2$. The stopped estimate then excludes a first exit on $[0,T_M]$. This proves \eqref{4.11}.
	
	Finally, $H^s(\R^3)\hookrightarrow L^\infty(\R^3)$ for $s\ge3$, and for $2\le p<\infty$,
	\[
	\|v_{a,R}(t)\|_{L^p}
	\le\|v_{a,R}(t)\|_{L^2}^{2/p}
	\|v_{a,R}(t)\|_{L^\infty}^{1-2/p}.
	\]
	Together with \eqref{4.11}, this gives
	\[
	U_{a,R}\to U_a
	\quad\text{in }C([0,T_M];L^p(\R^3))
	\quad\text{as }R\to\infty
	\]
	for every $2\le p\le\infty$.
\end{proof}

We next consider the Navier--Stokes equations with viscosity $\nu>0$,
\begin{equation}\label{4.14}
	\left\{
	\begin{aligned}
		\partial_tV_\nu+V_\nu\cdot\nabla V_\nu+\nabla P^\nu&=\nu\Delta V_\nu,\\
		\nabla\cdot V_\nu&=0,\\
		V_\nu(0)&=U_{a,R}(0).
	\end{aligned}
	\right.
\end{equation}
The case $\nu=1$ gives the original Navier--Stokes equations \eqref{1.1}, while $\nu=0$ gives the Euler equations \eqref{Euler}. The following lemma gives convergence to the smooth Euler flow on $[0,T_M]$ as $\nu\to0$.

\begin{lemma}\label{lem4.3}
	Fix the initial velocity $U_{a,R}(0)$ and its Euler evolution $U_{a,R}$ from Lemma~\ref{lem4.2}. For $\nu>0$, let $V_\nu$ be the maximal $H^3$ solution of \eqref{4.14}. For every integer $s\ge3$, there exist constants $\nu_s,C_s>0$ such that, whenever $0<\nu<\nu_s$, the solution $V_\nu$ is smooth on $[0,T_M]$ and satisfies
	\begin{equation}\label{4.15}
		\sup_{0\le t\le T_M}\|V_\nu(t)-U_{a,R}(t)\|_{H^s(\R^3)}\le C_s\nu,
	\end{equation}
	where $\nu_s$ and $C_s$ depend only on $s$, $T_M$, and $U_{a,R}$.
	Consequently,
	\[
	V_\nu\to U_{a,R} \quad\text{in }C([0,T_M];L^p(\R^3)) \quad\text{as }\nu\to0
	\]
	for every $2\le p\le\infty$.
\end{lemma}

\begin{proof}
	Set $v_\nu=V_\nu-U_{a,R}$ and denote by $P_{a,R}$ the pressure corresponding to $U_{a,R}$. Subtracting \eqref{Euler} from \eqref{4.14}, we have
	\[
	\left\{
	\begin{aligned}
		\partial_tv_\nu+(U_{a,R}+v_\nu)\cdot\nabla v_\nu+v_\nu\cdot\nabla U_{a,R}
		&=-\nabla(P^\nu-P_{a,R})+\nu\Delta v_\nu+\nu\Delta U_{a,R},\\
		\nabla\cdot v_\nu&=0,\qquad v_\nu(0)=0.
	\end{aligned}
	\right.
	\]
	
	Fix an integer $s\ge3$. By incompressibility and the standard commutator and product estimates in $H^s$,
	\[
	\begin{aligned}
		\frac12\frac{\dd}{\dd t}\|v_\nu\|_{H^s}^2+\nu\|\nabla v_\nu\|_{H^s}^2
		&\le C_s\bigl(\|U_{a,R}\|_{H^{s+1}}+\|v_\nu\|_{H^s}\bigr)\|v_\nu\|_{H^s}^2\\
		&\quad+\nu\|U_{a,R}\|_{H^{s+2}}\|v_\nu\|_{H^s}.
	\end{aligned}
	\]
	Since $\sup_{0\le t\le T_M}\|U_{a,R}(t)\|_{H^{s+2}}<\infty$, we have, as long as $t\le T_M$ and $\|v_\nu\|_{H^s}\le1$,
	\[
	\frac{\dd}{\dd t}\|v_\nu\|_{H^s}\le C\bigl(\|v_\nu\|_{H^s}+\nu\bigr)
	\]
for almost every $t$, where $C$ depends only on $s$, $T_M$, and $U_{a,R}$.
Since $v_\nu(0)=0$, Gr\"onwall's inequality yields
	\[
	\|v_\nu(t)\|_{H^s}\le C_{s,T_M,U_{a,R}}\nu.
	\]

We first take $s=3$ to show that $V_\nu$ exists up to $T_M$. Let $T_\nu^*$ be the maximal time of existence of $V_\nu$ in $H^3$, and choose $\nu_3>0$ such that $C_{3,T_M,U_{a,R}}\nu_3<1/2$. Since $v_\nu(0)=0$, a continuity argument gives
$\|v_\nu(t)\|_{H^3}\le C_{3,T_M,U_{a,R}}\nu$ for $0\le t<\min\{T_M,T_\nu^*\}$ and $0<\nu<\nu_3$. Hence
	\[
	\sup_{0\le t<\min\{T_M,T_\nu^*\}}\|V_\nu(t)\|_{H^3}\le\sup_{0\le t\le T_M}\|U_{a,R}(t)\|_{H^3}+C_{3,T_M,U_{a,R}}\nu.
	\]
If $T_\nu^*\le T_M$, then $V_\nu$ can be continued beyond $T_\nu^*$ by the continuation criterion in $H^3$, a contradiction. Thus $T_\nu^*>T_M$.
	
Since $H^3(\R^3)\hookrightarrow W^{1,\infty}(\R^3)$, we have
$\int_0^{T_M}\|\nabla V_\nu(t)\|_\infty\,\dd t<\infty$. For every integer $m\ge3$,
\[
\frac{\dd}{\dd t}\|V_\nu\|_{H^m}^2+2\nu\|\nabla V_\nu\|_{H^m}^2\le C_m\|\nabla V_\nu\|_\infty\|V_\nu\|_{H^m}^2.
\]
As $V_\nu(0)\in H^m$ for every $m\ge3$, Gr\"onwall's inequality gives $V_\nu\in C([0,T_M];H^m)$ for every such $m$. Smoothness in time follows from \eqref{4.14}.

For any fixed integer $s\ge3$, choose $\nu_s\le\nu_3$ such that $C_{s,T_M,U_{a,R}}\nu_s<1/2$. Repeating the continuity argument in $H^s$, we obtain
\[
\sup_{0\le t\le T_M}\|v_\nu(t)\|_{H^s}\le C_{s,T_M,U_{a,R}}\nu
\]
for $0<\nu<\nu_s$, which proves \eqref{4.15}.

Finally, Sobolev embedding and interpolation give
\[
\|v_\nu(t)\|_{L^p}\le\|v_\nu(t)\|_{L^2}^{2/p}\|v_\nu(t)\|_{L^\infty}^{1-2/p}\le C_s\|v_\nu(t)\|_{H^s}, \qquad 2\le p<\infty,
\]
while $\|v_\nu(t)\|_{L^\infty}\le C_s\|v_\nu(t)\|_{H^s}$. Hence \eqref{4.15} implies $V_\nu\to U_{a,R}$ in $C([0,T_M];L^p(\R^3))$ for every $2\le p\le\infty$.
\end{proof}

\subsection{Norm inflation for the Navier--Stokes equations}

By Theorem~\ref{thm4.1} and Lemmas~\ref{lem4.2} and \ref{lem4.3}, we obtain large growth of the $L^p$ norm for the Navier--Stokes equations with small viscosity $\nu>0$. We then rescale the solution to recover viscosity $1$.

\begin{proof}[Proof of Theorem~\ref{thm1.1}]
	Fix $2<p<3$ and $\varepsilon>0$, and choose $A>\max\{1,2\varepsilon^{-2}\}$. By Theorem~\ref{thm4.1}, there exist $M\ge2$ and $a>0$ such that the smooth Euler solution $U_a$ satisfies
	\[
	\|U_a(T_M)\|_p>A\|U_a(0)\|_p>0.
	\]
	
	By Lemma~\ref{lem4.2}, the compactly supported initial velocities $U_{a,R}(0)$ give Euler solutions satisfying \eqref{4.10} and \eqref{4.11}. In particular,
	\[
	\frac{\|U_{a,R}(T_M)\|_p}{\|U_{a,R}(0)\|_p}\to\frac{\|U_a(T_M)\|_p}{\|U_a(0)\|_p}>A \quad\text{as }R\to\infty.
	\]
	We may therefore fix $R$ sufficiently large that
	\begin{equation}\label{4.16}
		\|U_{a,R}(T_M)\|_p>A\|U_{a,R}(0)\|_p>0.
	\end{equation}
	By construction, $U_{a,R}(0)$ is smooth, compactly supported, divergence free, and axisymmetric without swirl.
	
	With $U_{a,R}$ and $T_M$ fixed, Lemma~\ref{lem4.3} and \eqref{4.15} imply that the solution $V_\nu$ of \eqref{4.14} exists smoothly on $[0,T_M]$ for sufficiently small $\nu>0$, and
	\[
	\sup_{0\le t\le T_M}\|V_\nu(t)-U_{a,R}(t)\|_p\to0 \quad\text{as }\nu\to0.
	\]
	Since $V_\nu(0)=U_{a,R}(0)$, \eqref{4.16} gives
	\[
	\frac{\|V_\nu(T_M)\|_p}{\|U_{a,R}(0)\|_p}\to\frac{\|U_{a,R}(T_M)\|_p}{\|U_{a,R}(0)\|_p}>A \quad\text{as }\nu\to0.
	\]
	Thus, for all sufficiently small $\nu>0$,
	\begin{equation}\label{4.17}
		\frac{\|V_\nu(T_M)\|_p}{\|U_{a,R}(0)\|_p}>2\varepsilon^{-2}.
	\end{equation}
	The solution $V_\nu$ remains axisymmetric by uniqueness. Its azimuthal component satisfies a homogeneous equation with zero initial data, so $V_\nu^\theta\equiv0$.
	
To normalize the viscosity to one, let \(\alpha=3/p-1>0\) and set
\begin{equation}\label{NS-scaling}
	\lambda=\left(\frac{2\|U_{a,R}(0)\|_p}{\nu\varepsilon}\right)^{1/\alpha}, \qquad
	u(t,x)=\frac{\lambda}{\nu}V_\nu\left(\frac{\lambda^2t}{\nu},\lambda x\right).
\end{equation}
Set \(t_\varepsilon=\nu T_M/\lambda^2\). Substituting into \eqref{4.14} yields \eqref{1.1} on \([0,t_\varepsilon]\), with pressure
\[
P_u(t,x)=\frac{\lambda^2}{\nu^2}P^\nu\left(\frac{\lambda^2t}{\nu},\lambda x\right).
\]
By Lemma~\ref{lem4.3}, \(V_\nu\in C([0,T_M];H^3(\R^3))\); hence the rescaled solution lies in \(C([0,t_\varepsilon];H^3(\R^3))\).

The initial velocity \(u_0(x)=(\lambda/\nu)U_{a,R}(0,\lambda x)\) is smooth and compactly supported, and it is divergence-free and axisymmetric without swirl. With this choice of \(\lambda\),
\begin{equation}\label{4.19}
	\|u_0\|_p=\frac{\lambda^{-\alpha}}{\nu}\|U_{a,R}(0)\|_p=\frac{\varepsilon}{2}<\varepsilon.
\end{equation}
At \(t=t_\varepsilon\), the same scaling gives \(\|u(t_\varepsilon)\|_p=(\lambda^{-\alpha}/\nu)\|V_\nu(T_M)\|_p\). Combining this with \eqref{4.19} and \eqref{4.17}, we obtain
\begin{equation}\label{4.20}
	\|u(t_\varepsilon)\|_p=\frac{\varepsilon}{2}\frac{\|V_\nu(T_M)\|_p}{\|U_{a,R}(0)\|_p}>\varepsilon^{-1}.
\end{equation}
	
	Finally, substituting the definition of $\lambda$ into $t_\varepsilon$ yields
	\begin{equation}\label{4.21}
		t_\varepsilon=T_M\nu^{1+2/\alpha}\left(\frac{\varepsilon}{2\|U_{a,R}(0)\|_p}\right)^{2/\alpha}\to0 \quad\text{as }\nu\to0.
	\end{equation}
	Since $M$, $a$, and $R$ are already fixed, we can choose $\nu>0$ sufficiently small that both \eqref{4.17} and $0<t_\varepsilon<\varepsilon$ hold. Together with \eqref{4.19} and \eqref{4.20}, this proves \eqref{1.2}.
	\end{proof}

	\section*{Acknowledgments}
	The authors thank Professors Changxing Miao and Xiaoyutao Luo for helpful discussions and comments on this work. This project was supported by the National Key Research and Development Program of China (Grant No. 2022YFA1005700). Q. Chen was partially supported by the National Natural Science Foundation of China (Grant Nos. 12471149 and 12526410). 

\section*{Declaration of AI Use}
ChatGPT~5.6 Sol was used to assist in the proof of the lower bound for the logarithmic energy in Proposition~\ref{prop3.6}. The authors used ChatGPT~6 Astra to revise the English and generate the figures. The authors reviewed the final manuscript and take full responsibility for its contents.

\end{document}